\documentclass[12pt,reqno]{amsart}
\usepackage[a4paper,hmargin=24mm,top=21mm,bottom=20mm]{geometry}
\usepackage[T1]{fontenc}
\usepackage{lmodern}
\usepackage{amssymb}
\usepackage{microtype}
\usepackage{tikz}
\usepackage[hidelinks]{hyperref}
\hypersetup{
  pdftitle={Sharp regularity in the degenerate Weyl problem},
  pdfauthor={Xumin Jiang and Yalong Shi},
  pdfsubject={A smooth metric on the two-sphere with a single curvature zero and no C2 isometric embedding in Euclidean three-space},
  pdfkeywords={Weyl problem, isometric embedding, nonnegative Gauss curvature, isolated zero, convex surface}
}
\numberwithin{equation}{section}
\newtheorem{theorem}{Theorem}[section]
\newtheorem{lemma}[theorem]{Lemma}
\newtheorem{proposition}[theorem]{Proposition}
\theoremstyle{remark}

\newcommand{\R}{\mathbb R}

\DeclareMathOperator{\cof}{cof}
\newcommand{\II}{\mathrm{II}}
\newcommand{\dist}{\operatorname{dist}}
\newcommand{\dd}{\,\mathrm d}
\definecolor{curveink}{RGB}{26,62,90}
\definecolor{markink}{RGB}{157,65,30}
\tikzset{
  sketch/.style={font=\small,>=stealth,line cap=round,line join=round,
                 every node/.style={inner sep=2pt}},
  axisline/.style={black!72,thin,->},
  outline/.style={draw=curveink,line width=.85pt},
  accent/.style={draw=markink,line width=.9pt},
  guide/.style={black!55,densely dashed,thin},
  tickline/.style={draw=black!80,thin},
  region/.style={fill=curveink!7,draw=curveink,line width=.8pt}
}

\title[Sharp regularity in the degenerate Weyl problem]{Sharp regularity in the degenerate Weyl problem}
\author{Xumin Jiang}
\address{Xumin Jiang, Department of Mathematics,\newline\indent
Great Bay University, Dongguan 523000, China}
\email{xjiang@gbu.edu.cn}

\author{Yalong Shi}
\address{Yalong Shi, School of Mathematics,\newline\indent
Nanjing University, Nanjing 210093, China}
\email{shiyl@nju.edu.cn}
\date{December 19, 2026}

\begin{document}
\setlength{\abovedisplayskip}{5pt plus 2pt minus 2pt}
\setlength{\belowdisplayskip}{5pt plus 2pt minus 2pt}

\begin{abstract}
We prove the existence of a smooth metric on $S^2$ whose Gauss curvature is
positive except at one point and admits no $C^2$ isometric
embedding in $\R^3$. This answers a question of Guan and Li. 
\end{abstract}

\maketitle

\section{Introduction}\label{sec:intro}
Let $g$ be a  metric on $S^2$ with Gauss curvature $K$.
When $K>0$, the isometric embedding problem of Weyl \cite{Weyl} asks whether one can find isometric embedding of $(S^2,g)$ into $\R^3$ with good regularity. The original Weyl problem
was solved by Lewy \cite{Lewy} for real analytic metrics in 1938 and by
Nirenberg \cite{Nir} for $C^4$ metrics in 1953. See also Pogorelov
\cite{Pog49,Pog} for the geometric approach to this problem.

For $K\geq 0$, Pogorelov \cite{Pog71} constructed a
$C^{2,1}$ metric with sign-changing Gaussian curvature which
admits no local $C^2$ isometric embedding in $\R^3$.
Nadirashvili and Yuan \cite{NY} later modified Pogorelov's
construction to obtain a counterexample with nonnegative
Gaussian curvature. On the other hand, Lin \cite{Lin} proved
that every sufficiently smooth metric with nonnegative Gaussian
curvature admits a local $C^2$ isometric embedding in $\R^3$.
%Thus, for the smooth metrics considered in this paper, the obstruction to $C^2$ isometric embedding is global.

For the global problem, Guan and Li \cite{GL} and Hong and Zuily
\cite{HZ} proved that every $C^4$ metric on $S^2$ with $K\geq0$
admits a convex $C^{1,1}$ isometric embedding in $\R^3$ in 1994-1995. Their idea is to approximate the given metric by a family of metrics with strictly positive Gauss curvature and prove uniform $C^2$ estimates for the family of isometric embeddings given by Nirenberg's theorem. By taking subsequential limit, one get the $C^{1,1}$ isometric embedding of the original non-negatively curved metric. On the other hand,
Iaia \cite{Iaia} constructed a real analytic metric with $K>0$
except at one point which admits no $C^3$ isometric embedding. This leaves open the problem of optimal regularity for the degenerate Weyl problem. In particular,
Guan and Li \cite[Question~1]{GL} asked whether there is a smooth
metric with $K\geq0$ which admits no $C^2$ isometric embedding into $\R^3$.

The regularity problem for isometric embedding is closely related to regularity of planar Monge-Amp\`ere equations.
Guan \cite{Guan97} studied the planar Monge-Amp\`ere equation
\[
 \det D^2u=f(x,y).
\]
He proved that a convex $C^{1,1}$ solution is smooth near
the origin if $f$ is smooth,
\[
 f(x,y)\sim x^{2l}+By^{2m},
\]
for some positive integers $l\leq m$ and $B\geq0$, and
$u_{yy}\geq c>0$ almost everywhere.
Guan and Sawyer \cite{GS} subsequently proved that a convex
$C^{1,1}$ isometric embedding of a smooth sphere metric
with nonnegative Gaussian curvature is smooth if, near
each zero $q$ of $K$,
\[
 K(p)\sim d_g(p,q)^{2m}
\]
for some positive integer $m$, and the mean curvature of
the embedding is bounded below by a positive constant
almost everywhere. Daskalopoulos and Savin
\cite{DS} established $C^{2,\delta}$ regularity, for some
$\delta>0$, for convex solutions of
\[
 \det D^2u=|x|^\alpha,\qquad \alpha>0,
\]
in dimension two. 

The first author \cite{Jiang} proved local $C^{2,1}$
regularity for a $C^{1,1}$ isometric embedding of the form
\[
 X(x,y)=(x,y,u(x,y))
\]
provided that the metric is $C^4$ in these coordinates
with $K\geq0$ and
$u$ is weakly convex.  In addition, any radially symmetric convex \(C^{1,1}\) solution of
the Monge-Amp\`ere equation
\[
 \det D^2u=k
\]
in a disc centered at the origin is of class \(C^{2,1}\),
provided that \(k\in C^3\) and \(k\geq0\). 

More recently, Li and Su \cite{LiSu} proved that a smooth
metric on $S^2$ with nonnegative Gaussian curvature admits
a global $C^{2,1}$ isometric embedding if $K$ has only
finitely many zeros and $\nabla_g^2K$ is positive definite
at each zero.\\

Despite all the progress on improving the regularity, in this paper we shall prove that the $C^{1,1}$ result of Guan-Li and Hong-Zuily cannot be improved in general, thus answering Guan-Li's question in affirmative. 

\begin{theorem}\label{thm:main}
There exist a smooth Riemannian metric $g$ on $S^2$ and a point
$q\in S^2$ with
\[
 K(q)=0,\qquad K>0\quad\text{on }S^2\setminus\{q\},
\]
such that the metric $g$ admits no global $C^2$ isometric
embedding in $\R^3$.
\end{theorem}

It follows from
Pakzad \cite{Pakzad} and the rigidity theorem of Pogorelov
\cite{Pog} that every $C^{1,1}$ isometric embedding is convex
and unique up to a rigid motion. In particular, for the metric
in Theorem~\ref{thm:main}, every such embedding fails to be
$C^2$ near $q$.

We also obtain an analogous counterexample for the regularity of planar
Monge-Amp\`ere equation. More precisely, there exists a
nonnegative function \(k\in C^\infty(\overline{B}_1)\) with
\(k^{-1}(0)=\{0\}\) such that the unique convex solution of
\(\det D^2u=k\) in \(B_1\subset\mathbb{R}^2\) with zero boundary
values is strictly convex and belongs to
\(C^{1,1}(\overline{B}_1)\cap C^\infty(B_1\setminus\{0\})\),
but fails to be \(C^2\) at the origin. Since the proof is similar
to that of Theorem \ref{thm:main}, we defer the details  to the next revision.

\medskip
We now outline the proof. We construct a one parameter family of smooth metrics
on $S^2$, each with a single curvature zero at $q$ and with strictly positive curvature elsewhere. Suppose that
every metric in this family admits a $C^2$ isometric embedding.
By the Gauss equation, the second fundamental form at $q$ has
rank zero or one.

All the metrics we construct admit the same reflection symmetry fixing a geodesic
$\gamma$ through $q$. We choose $K$ to vanish quadratically at
$q$ in the direction perpendicular to $\gamma$. Along $\gamma$,
$K$ vanishes to infinite order at $q$, but at different rates on
the two sides. We use this asymmetry to estimate the size of
sections cut out by planes parallel to the tangent plane at $q$.
These estimates rule out the rank zero possibility.

By rigidity, the reflection symmetry forces the positive principal
direction at $q$ to be either tangent or perpendicular to $\gamma$.
We arrange for the two alternatives to occur at opposite ends of
the family. Although we have only $C^1$ convergence of the embeddings
as the parameter varies, we prove that each alternative persists
for nearby parameters. This contradicts the connectedness of the
parameter interval. Consequently, there must be one metric in this family do not admit $C^2$ isometric embedding into $\R^3$.

\medskip
In Section~\ref{sec:prelim} we collect some facts about tangent
graphs and the planar Monge-Amp\`ere equation.
Section~\ref{sec:local} is devoted to the local problem and the
proof of Proposition~\ref{prop:nonflat}. In Section~\ref{sec:global}
we construct the family of metrics and complete the proof
of Theorem~\ref{thm:main}.

\medskip
\noindent\textbf{AI disclosure.}
Over the course of several months, we developed a sequence of counterexamples in which the optimal regularity of the isometric embedding was progressively lowered from \(C^{2,\alpha}\) to \(C^2\), and ultimately to \(C^{1,1}\). In parallel, we reduced the zero-curvature set from a line segment to a countable set of points, and finally to a single isolated point. Throughout this process, we made extensive use of ChatGPT 6.0 and 6.2 to explore possible constructions and refine the proofs. Through sustained discussions with these models, we identified promising approaches and guided the direction of the research.

\medskip
\noindent\textbf{Acknowledgments.}
The first author thanks Yanyan Li for introducing him to the degenerate
Weyl problem during his time at Rutgers University and for guiding
his early work on it. The second author's interest in the degenerate Weyl problem also arose when he was at Rutgers University from 2017 to 2018. He thanks Jian Song for his invitation and thanks Jian Song and Yanyan Li for helpful discussions on fully nonlinear equations in geometry.

\section{Preliminaries}\label{sec:prelim}
We take the inward unit normal and denote the second fundamental
form by $\II$, so that $\II\geq0$ on a convex surface.
We use the notation
\[
 a\sim b\quad\Longleftrightarrow\quad
 c\leq\frac{a}{b}\leq C
\]
for positive quantities, with $c,C>0$ independent of the scale
under consideration.

\subsection{Tangent graphs and normal coordinates}

We shall prescribe the Gauss curvature in intrinsic normal coordinates.
We write the equation in the tangent plane, keeping track of
the change of coordinates.

Fix $p$ on the surface, let $X$ be a locally convex $C^2$ isometric
immersion, and write $\nu$ for its inward unit normal. For a fixed unit vector
$e$ the height $w=\langle X-X(p),e\rangle$ satisfies the
Darboux equation in intrinsic coordinates \cite[Eq.~(1)]{Khuri},
\[
 \det\!\bigl(\partial_i\partial_j w-\Gamma^k_{ij}(g)\,\partial_k w\bigr)
 =K\,\det(g_{ij})\bigl(1-|\nabla_g w|_g^2\bigr).
\]
Indeed, one can obtain this by taking determinants in
$\nabla_g^2w=\langle\nu,e\rangle\II$ and using
\[
 \det(\II_{ij})=K\,\det(g_{ij}),\qquad
 \langle\nu,e\rangle^2=1-|\nabla_g w|_g^2 .
\]

Take $e=\nu(p)$. Choose orthonormal coordinates at $p$ and use
$dX_p$ to identify $T_pS^2$ with the tangent plane at $X(p)$.
For a nearby point $q$, let $z=P(q)$ be the orthogonal projection
of $X(q)-X(p)$ onto this plane. Since $P(p)=0$ and $dP_p=I$,
$P$ is locally invertible. We write $\Psi(z)$ for the geodesic
normal coordinates of the same point and $u(z)$ for its height. Consequently, we have
\[
 \Psi(z)=\exp_p^{-1}(q),\qquad u(z)=w(q),\qquad q=P^{-1}(z).
\]
The surface is thus the graph $(z,u(z))$, with
$u(0)=0$, $Du(0)=0$, $\Psi(0)=0$ and $D\Psi(0)=I$.
Convexity also gives $u\geq0$.

Let $G$ be the metric in graph coordinates. We have
\[
 G_{ij}=\delta_{ij}+u_i u_j,\qquad \det G=1+|Du|^2,\qquad
 \II_{ij}=\frac{u_{ij}}{\sqrt{1+|Du|^2}}.
\]
In particular $\II(p)=D^2u(0)$. Taking determinants, we obtain
\begin{equation}\label{eq:graph}
 \det D^2u(z)=K(\exp_p\Psi(z))(1+|Du(z)|^2)^2 =:f(z).
\end{equation}
One can also see the cancellation directly in the Darboux
equation. The inverse metric and the Christoffel symbols are
\[
 G^{ij}=\delta_{ij}-\frac{u_i u_j}{1+|Du|^2},\qquad
 \Gamma^k_{ij}(G)=G^{kl}u_l u_{ij}=\frac{u_k u_{ij}}{1+|Du|^2}.
\]
Consequently
\[
 (\nabla_G^2u)_{ij}=u_{ij}-\Gamma^k_{ij}(G)u_k
   =\frac{u_{ij}}{1+|Du|^2},\qquad
 1-|\nabla_Gu|_G^2=\frac{1}{1+|Du|^2}.
\]
Substitution gives \eqref{eq:graph}.

We shall suppress $\exp_p$ when writing $K$ in normal coordinates.

Let $L>0$ bound the Lipschitz constant of $Du$ on $B_{2r}$.
Since $Du(0)=0$, for $z\in B_r$ we have $z-Du(z)/L\in B_{2r}$.
Taylor's inequality gives
\[
 0\leq u(z-Du(z)/L)\leq u(z)-|Du(z)|^2/(2L).
\]
In particular, on a tangent section $S_h=\{z\in B_r:u(z)<h\}$
we have
\begin{equation}\label{eq:projection}
 |Du|^2\leq 2L u\leq 2L h .
\end{equation}

\medskip
\noindent\emph{The fixed geodesic.}
We label each reflection by the tangent line it fixes. In an orthonormal
frame at $q$, let $\mathcal R_y$ denote an isometric involution
fixing $q$ whose differential fixes the $y$-axis pointwise and
reverses the $x$-axis.
By equivariance of the exponential map, in the corresponding normal
coordinates we have
\[
 \mathcal R_y(\xi,\eta)=(-\xi,\eta).
\]
Its fixed set near $q$ is the geodesic $\gamma(t)=\exp_q(0,t)$.

For a global embedding of $S^2$, apply rigidity to $X$ and $X\circ\mathcal R_y$. The resulting
rigid motion fixes $X(q)$, preserves the inward normal and
acts on the tangent plane by $(x,y)\mapsto(-x,y)$.
With origin $X(q)$ and third axis along the normal, this is the
reflection in the plane $x=0$,
\[
 (x,y,z)\longmapsto(-x,y,z).
\]
The tangent graph satisfies $u(-x,y)=u(x,y)$, and the image of
$\gamma$ is locally the curve $(0,y,u(0,y))$. In particular,
if $X$ is $C^2$, then $u_{xy}(0,0)=0$, so the $x$- and
$y$-axes are principal directions at $q$.

\subsection{The partial Legendre transform}\label{subsec:leg}
For applications of the partial Legendre transform to
degenerate Monge-Amp\`ere equations in the plane, see
\cite{Guan97,GS, DS,SW}. We now recall the formulas we need.
For a convex function $v(x,y)$, fix $x$ and replace $y$ by
the slope $p=v_y(x,y)$. Wherever this change is invertible, put
\[
 T(x,p)=p\,y-v(x,y),\qquad y=y(x,p).
\]
For $v\in C^2$ with $v_{yy}>0$ this defines a local change of
coordinates. Differentiating $p=v_y$ and the expression for $T$
gives, with the derivatives of $v$ evaluated at $(x,y(x,p))$,
\begin{equation}\label{eq:leg}
 T_p=y,\quad T_x=-v_x,\quad
 T_{pp}=\frac1{v_{yy}},\quad T_{xp}=-\frac{v_{xy}}{v_{yy}},\quad
 T_{xx}=-\frac{\det D^2v}{v_{yy}}.
\end{equation}
In particular, $T$ is convex in $p$ and concave in $x$.
If $\det D^2v=f(x,y)$, then
\begin{equation}\label{eq:legpde}
 T_{xx}+f(x,T_p)T_{pp}=0 .
\end{equation}
We also use these formulas with $x$ and $y$ interchanged.

\medskip
\noindent\emph{Estimates where $K>0$.}
We record the interior estimate we shall use in passing to the limit in
families of embeddings. Suppose that convex $C^2$ tangent graphs
and their coordinate maps have uniform $C^{1,1}$ bounds, and that
the metrics are uniformly positive definite with bounded $C^4$
norms in a fixed intrinsic chart.
On a disc where $K$ is bounded below by a positive constant,
the density $f$ in \eqref{eq:graph} is uniformly positive and
uniformly Lipschitz. The Hessian bound then gives
$cI\leq D^2u\leq CI$. The map $(x,y)\mapsto(x,u_y)$ and its inverse
are uniformly Lipschitz. Consequently, the coefficient $f(x,T_p)$
in \eqref{eq:legpde} has a uniform Lipschitz bound and the equation
for $T$ is uniformly elliptic. For any fixed
$0<\alpha<1$, interior Schauder theory gives
$T\in C^{2,\alpha}_{\rm loc}$ by \cite[Theorem~6.17]{GT} and a
uniform $C^{2,\alpha}$ bound on smaller discs by
\cite[Theorem~6.2]{GT}. The identities \eqref{eq:leg} give the
same bound for the graphs.

To recover the same bound in intrinsic coordinates, let $P$
be the tangent projection and $G=I+Du\otimes Du$.
Differentiating $P^*G=g$ gives
\[
 \partial_{ij}P^a=\Gamma(g)^k_{ij}\partial_kP^a
  -\Gamma(G)^a_{bc}(P)\partial_iP^b\partial_jP^c .
\]
The right side is uniformly $C^{0,\alpha}$. Thus $P$ and
the embedding $(P,u\circ P)$ are uniformly $C^{2,\alpha}$
on smaller charts. With smooth bounds on the metrics, iteration
of these estimates gives bounds of every order. In particular,
a $C^1$ limit of such embeddings is smooth wherever the limiting
curvature is positive.

\subsection{An adjoint identity}\label{subsec:adjoint}
Let $u$ be a convex $C^2$ function defined near the origin with $Du(0)=0$
and $D^2u>0$ off the origin. Write $f=\det D^2u$. We first take
$p=u_y(x,y)$. The map $(x,y)\mapsto(x,p)$ is a homeomorphism
between neighborhoods of the origin and a diffeomorphism away from the origin.

Write $T$ for the partial Legendre transform of $u$
with respect to $y$, defined by
\[
 T(x,p)=\sup_y\{py-u(x,y)\}
       =py-u(x,y),\qquad p=u_y(x,y).
\]
Writing
\[
 \rho(x,p)=\frac{1}{u_{yy}(x,y(x,p))},
 \qquad \tilde f(x,p)=f(x,y(x,p)),
\]
we have
\[
 T_{pp}=\rho,\qquad T_{xx}=-\tilde f\rho,
 \qquad \rho\dd x\dd p=\dd x\dd y.
\]
In particular $\rho$ is locally
integrable. For $\psi$ smooth and compactly supported in the
$(x,p)$ chart, constant near zero, we have
\begin{equation}\label{eq:adjoint}
 \begin{aligned}
 \int [\psi_{xx}+f\psi_{pp}]_{p=u_y}\dd x\dd y
 &=\int \rho(\psi_{xx}+\tilde f\psi_{pp})\dd x\dd p\\
 &=\int(T_{pp}\psi_{xx}-T_{xx}\psi_{pp})\dd x\dd p=0 .
 \end{aligned}
\end{equation}
In the first integral only $\psi$ is differentiated and its
derivatives are then evaluated at $(x,u_y(x,y))$; the coefficient
is $f(x,y)$. For the last equality, we integrate twice by parts to
obtain $\int T(\psi_{xxpp}-\psi_{ppxx})\dd x\dd p=0$. Both
$\psi_{xx}$ and $\psi_{pp}$ vanish near the origin, so no regularity
of the inverse at the origin is required.

We also record the calculation for the test functions shall use later.
Let $s=s(x)$ be smooth with its only zero at $0$, put $g=(s')^2$,
and set
\[
 r=(p^2+s(x)^2)^{1/2},\qquad
 \psi=-\int_r^\infty\chi(t)\omega(t)\dd t .
\]
Here $\chi$ is smooth with compact support in a sufficiently small
interval of positive radii, and $\omega$ is smooth and positive
there. We take the outer radius small enough that $\psi$ is
supported in the chart. Since $r_x=ss'/r$ and $r_p=p/r$,
\[
 r_x^2+g r_p^2=g,\qquad r_{xx}+g r_{pp}=\frac{g+s s''}{r}.
\]
Differentiating first with coefficient $g$ and then adding
$(\tilde f-g)\psi_{pp}$ gives
\begin{equation}\label{eq:radialtest}
 \begin{aligned}
 \psi_{xx}+\tilde f\psi_{pp}
  &=\chi'(r)\omega(r)(r_x^2+\tilde f r_p^2)+\chi(r)D,\\
 D&=g\omega'(r)+\frac{g+s s''}{r}\omega(r)
          +(\tilde f-g)\partial_p(\omega(r)r_p).
 \end{aligned}
\end{equation}

\section{The local problem and Monge-Amp\`ere estimates}\label{sec:local}\label{sec:smooth}

Let $g$ be a smooth metric on a disc centered at $q$. Suppose that
in geodesic normal coordinates $(\xi,\eta)$ the reflection
$\mathcal R_y(\xi,\eta)=(-\xi,\eta)$ is an isometry. Let
$\gamma(t)=\exp_q(0,t)$ and put $k(t)=K(\gamma(t))$. We assume
that $K_{\xi\xi}(q)>0$, $k(0)=0$ and, for $0<t<t_0$,
\begin{equation}\label{eq:profiles}
 k(t)=e^{-1/t},\qquad k(-t)=e^{-1/t^3}.
\end{equation}
Since $K$ is even in $\xi$, Taylor's formula gives
\begin{equation}\label{eq:normal}
 K(\xi,\eta)=A(\xi,\eta)\xi^2+k(\eta),\qquad 0<c\leq A\leq C
\end{equation}
on a small disc. In fact,
\[
 A(\xi,\eta)=\int_0^1(1-t)\,\partial_{\xi\xi}K(t\xi,\eta)\dd t,
 \qquad A(0,0)=\tfrac12\partial_{\xi\xi}K(0,0)>0 .
\]
The main result of this section is the following proposition, showing that the symmetry and asymmetry properties above will force the second fundamental form of any $C^2$ local isometric embedding realizing the given symmetry as a plane reflection to have rank one at $q$.
\begin{proposition}\label{prop:nonflat}
Under the above assumptions, let $X$ be a convex $C^2$ isometric
embedding of a neighborhood of $q$ into $\R^3$. If $X$ carries
$\mathcal R_y$ to reflection in a plane, then
\[
 \operatorname{rank}\II(q)=1 .
\]
\end{proposition}

Note that for a global embedding we work with later, the reflection hypothesis follows from
rigidity. We shall first use the infinite order vanishing of $k$ and
then its different rates of vanishing on the two sides of $q$.

\subsection{The equation on a tangent section}
Take the tangent graph at $q$ with the positive $y$-axis along
$\dot\gamma(0)$ direction. We have $u(0)=0$, $Du(0)=0$ and
\[
 u(-x,y)=u(x,y),\qquad
 \Psi(-x,y)=\bigl(-\Psi^1(x,y),\Psi^2(x,y)\bigr).
\]
Here $y$ measures displacement in the tangent plane, whereas
$\eta$ on the fixed geodesic is the signed arclength. In particular,
\[
 \Psi(0,y)=\left(0,\int_0^y\sqrt{1+u_y(0,v)^2}\dd v\right).
\]

Away from the origin the graph is strictly convex by
\eqref{eq:graph} and \eqref{eq:normal}, and smooth by
Section~\ref{subsec:leg}. We will use the following estimates on $S_h$:
\begin{equation}\label{eq:marking}
 f(x,y)\geq cx^2,\qquad |f(x,y)-k(y)|\leq C(x^2+h).
\end{equation}
Indeed, we have $\Psi^1(0,y)=0$ and $\partial_x\Psi^1(0,0)=1$, so the
first inequality follows from \eqref{eq:normal}. For the second,
put $\tilde K=K\circ\Psi$. Since $\tilde K$ is even in $x$ and $C^{1,1}$,
$\tilde K(x,y)=\tilde K(0,y)+O(x^2)$. Convexity and evenness give
$u(0,v)\leq u(0,y)\leq u(x,y)<h$ between $0$ and $y$. Thus
by \eqref{eq:projection},
\[
 |\Psi^2(0,y)-y|\leq\tfrac12\left|\int_0^y u_y(0,v)^2\dd v\right|
       \leq Ch|y| .
\]
It follows that $\tilde K(0,y)=k(y)+O(h)$. Since
$(1+|Du|^2)^2=1+O(h)$, this proves \eqref{eq:marking}.

\begin{figure}[htbp]
\centering
\begin{tikzpicture}[sketch]
 \draw[axisline] (-5,0)--(3.8,0) node[right] {$y$};
 \draw[axisline] (0,-.23)--(0,2.02) node[above] {$u$};
 \draw[guide] (-3.9,1.32)--(-3.9,-2.23);
 \draw[guide] (2.5,1.32)--(2.5,-2.23);
 \draw[accent] (-4.65,1.32)--(3.15,1.32) node[right] {$h$};
 \draw[outline] (-4.22,1.8) .. controls (-4.12,1.64) and (-4.01,1.47) .. (-3.9,1.32)
       .. controls (-3.24,.42) and (-2.38,0) .. (0,0)
       .. controls (1.55,0) and (2.16,.47) .. (2.5,1.32)
       .. controls (2.56,1.47) and (2.62,1.64) .. (2.67,1.8);
 \fill[curveink] (0,0) circle (1.25pt) node[below left] {$q$};
 \node[curveink] at (-2.7,.87) {$u(0,y)$};
 \fill[markink] (-3.9,1.32) circle (1.65pt) (2.5,1.32) circle (1.65pt);
 \begin{scope}[yshift=-18mm]
  \draw[region] (-3.9,0) .. controls (-3.9,1.16) and (2.5,1.16) .. (2.5,0)
              .. controls (2.5,-1.16) and (-3.9,-1.16) .. cycle;
  \draw[axisline] (-5,0)--(3.8,0) node[right] {$y$};
  \draw[axisline] (0,-1.06)--(0,1.04) node[above] {$x$};
  \node[curveink] at (-1.65,.43) {$S_h$};
  \fill (0,0) circle (1.25pt) node[below right] {$0$};
  \fill[markink] (-3.9,0) circle (1.65pt) node[below left] {$-T_-(h)$};
  \fill[markink] (2.5,0) circle (1.65pt) node[below right] {$T_+(h)$};
 \end{scope}
\end{tikzpicture}
\caption{The graph over the fixed axis and the section $S_h$.
Reflection fixes each of the two intercepts.}
\label{fig:fixed-geodesic}
\end{figure}
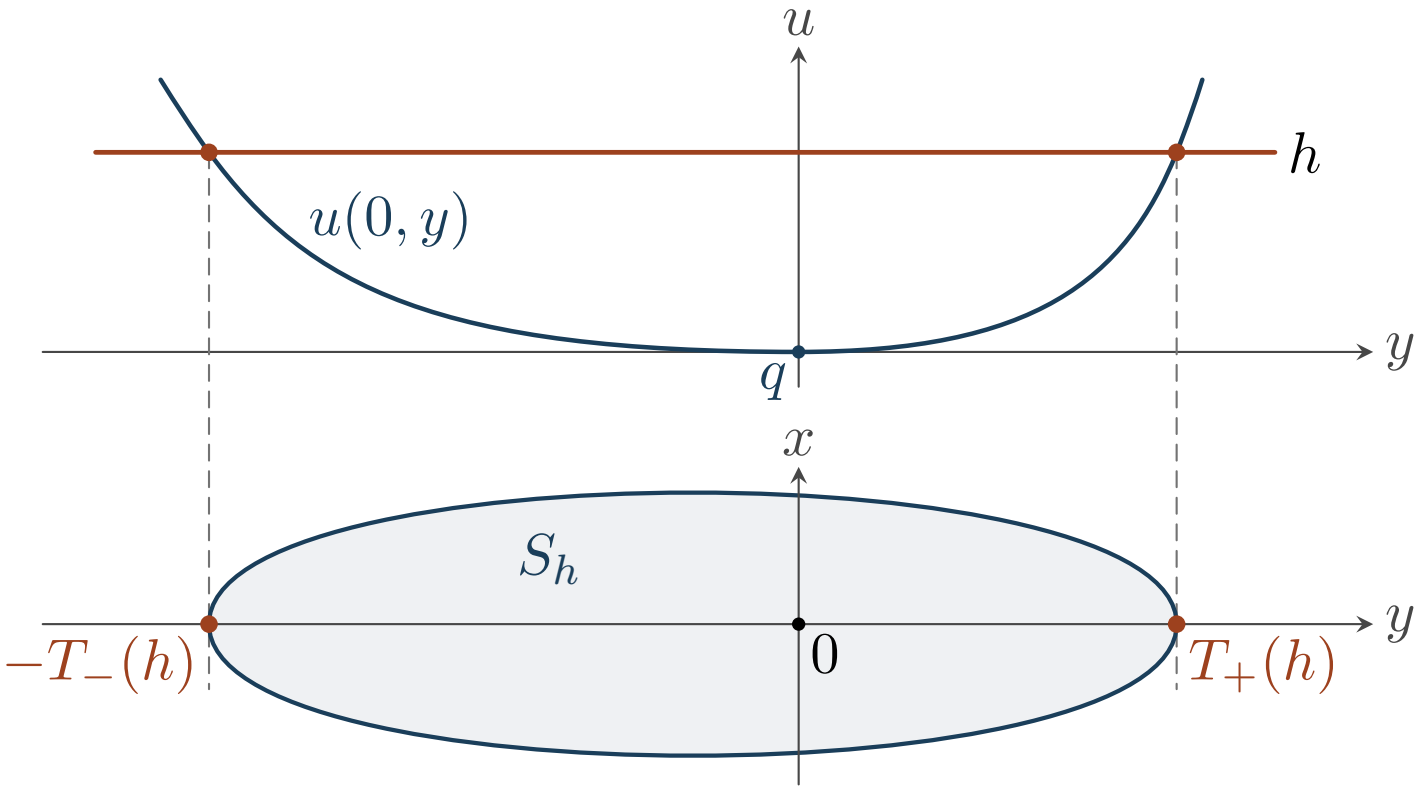

By strict convexity, we have $u>0$ off the origin. 
Thus for $0<h<\min_{\partial B_r}u$ the section $S_h$ is compactly
contained in $B_r$ and $u=h$ on its boundary. Its transverse
extent and its two intercepts on the fixed line are
\[
 X_h=\sup_{S_h}|x|,\qquad T_\pm(h)=\sup_{S_h}(\pm y),\qquad
 Y_h=\max\{T_+(h),T_-(h)\}.
\]
Since $u$ is convex and even in $x$, we always have
$u(0,y)\leq u(x,y)$. Thus the intercepts are determined by
\[
 u(0,T_+(h))=u(0,-T_-(h))=h .
\]
In particular, these distances need not agree; see Figure~\ref{fig:fixed-geodesic}.

\subsection{A criterion for positive normal curvature}\label{subsec:criterion}

Put $R_h=\max\{X_h,Y_h\}$. We will use the following lemma both
in the local problem and in the proof of openness in
Section~\ref{sec:global}.

\begin{lemma}\label{lem:geometry}
For all sufficiently small heights $h$, we have
\begin{equation}\label{eq:width}
 X_h^2Y_h \leq Ch .
\end{equation}
Moreover, there is a $\kappa_0\in(0,1/4)$ such that for every
$0<\kappa\leq\kappa_0$ the following holds. If at one sufficiently
small height $h_0$ we have
\begin{equation}\label{eq:criterion}
 R_{h_0}\leq h_0^\kappa ,
\end{equation}
then $u_{yy}(0)>0$. In particular, if $u_{yy}(0)=0$, then
$Y_h/h^\alpha\to\infty$ for every $\alpha>0$.
\end{lemma}

For fixed $\kappa$ the threshold for $h_0$ can be taken uniformly
when the chart size and the lower bound for $A$ are fixed, the
$C^1$ norm of $A$ and the $C^{1,1}$ norms of $u,\Psi$ are
bounded, and $k$ is as in \eqref{eq:profiles}. We always require
the section at $h_0$ to be compactly contained in the chart.

One can see the meaning of the estimate in the following
example. For $\mu>0$ let
\[
 v_\mu(x,y)=\frac{A_0}{12\mu}x^4+\frac{\mu}{2}y^2,
 \qquad A_0=A(0,0).
\]
Then $\det D^2v_\mu=A_0x^2$. The ratio $Y_h^2/(2h)=1/\mu$
is exactly the radius of curvature at the origin of the parabola
cut out by the plane $x=0$. If we replace
$y$ by the slope $p=(v_\mu)_y$ and put $s=\sqrt{A_0}\,x^2/2$,
then
\[
 v_\mu<h\quad\Longleftrightarrow\quad
 p^2+\tfrac23s^2<2\mu h .
\]
Thus the two halves of the section fold onto the same half
ellipse. Its two radii are comparable to $h/Y_h$.

\begin{figure}[htbp]
\centering
\begin{tikzpicture}[sketch]
 \begin{scope}[x=2.52cm,y=1.44cm]
  \path[fill=curveink!6] plot[domain=0:360,samples=145,variable=\t]
    ({sign(cos(\t))*sqrt(abs(cos(\t)))},{sin(\t)})--cycle;
  \path[fill=curveink!14] plot[domain=-90:90,samples=85,variable=\t]
    ({sqrt(abs(cos(\t)))},{sin(\t)})--cycle;
  \draw[outline] plot[domain=0:360,samples=145,variable=\t]
    ({sign(cos(\t))*sqrt(abs(cos(\t)))},{sin(\t)})--cycle;
  \draw[axisline] (-1.14,0)--(1.22,0) node[right] {$x$};
  \draw[axisline] (0,-1.16)--(0,1.28) node[above] {$y$};
  \node[above left] at (0,1) {$Y_h$};
  \node[below right] at (1,0) {$X_h$};
  \node[curveink] at (-.38,.44) {$S_h$};
  \foreach \v in {-.68,.68}{
   \draw[markink,line width=1.25pt] (\v,-.88668)--(\v,.88668);}
  \fill (0,0) circle(1.35pt);
 \end{scope}
 \draw[black!70,->,line width=.75pt] (4.02,0)--(6.67,0)
     node[midway,above=3pt] {$(x,y)\mapsto(s,p)$};
 \begin{scope}[shift={(7.97,0)},x=1.44cm,y=1.44cm]
   \path[fill=curveink!14] (0,-1) arc[start angle=-90,end angle=90,x radius=1.224745,y radius=1]--cycle;
   \draw[outline] (0,-1) arc[start angle=-90,end angle=90,x radius=1.224745,y radius=1];
   \draw[axisline] (-.14,0)--(1.75,0) node[right] {$s$};
   \draw[axisline] (0,-1.16)--(0,1.28) node[above] {$p$};
   \draw[markink,line width=1.25pt] (.56633,-.88668)--(.56633,.88668);
   \draw[guide] (0,-.79) arc[start angle=-90,end angle=90,radius=.79];
   \fill (0,0) circle(1.35pt);
   \node[above left] at (0,1) {$\mu Y_h$};
   \draw[black!65,thin] (.655,.441)--(1.27,.80) node[right] {$r=\mathrm{const.}$};
 \end{scope}
\end{tikzpicture}
\caption{For $v_\mu$ the two marked chords have the same image.
The dashed semicircle is a level set of $r=(p^2+s^2)^{1/2}$.}
\label{fig:fold}
\end{figure}
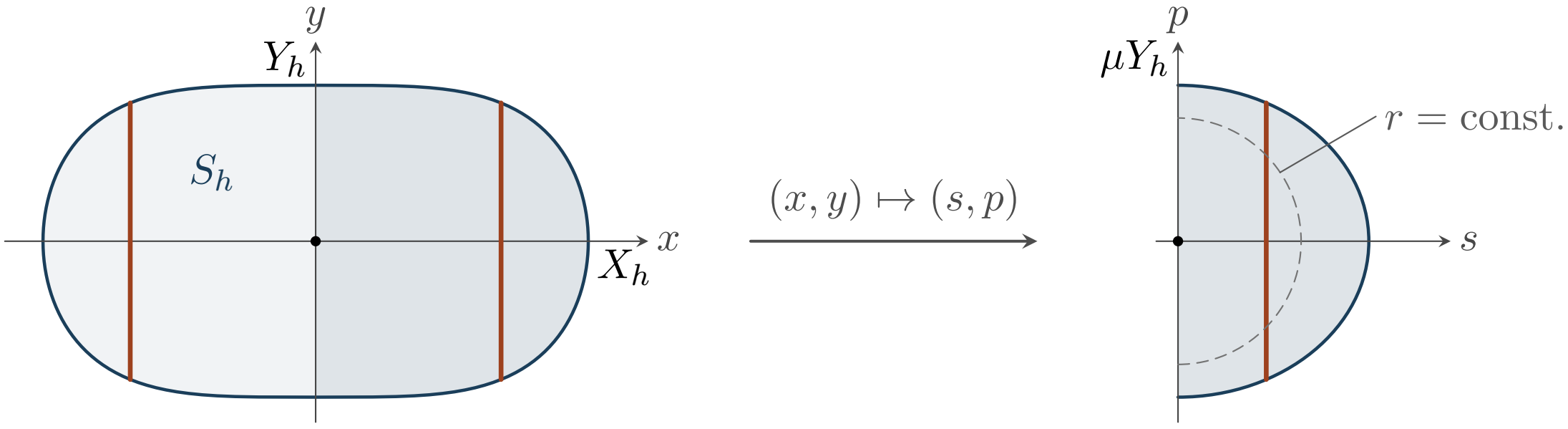

For a general solution we need only two features of
Figure~\ref{fig:fold}: a small half disc lies in the image,
and a definite portion of the section maps to an annulus of
comparable radius. We use the first to find a suitable test function
and the second to bound its integral from below.

\begin{proof}[Proof of Lemma \ref{lem:geometry}]
We shall first propagate \eqref{eq:criterion} to smaller heights. We
then apply \eqref{eq:adjoint} with $p=u_y$ to bound $Y_h^2/h$
at the resulting sequence of heights.

\medskip
\noindent\emph{Step 1. The normalized sections.}\par\nopagebreak

Let $\Omega_h$ be the image of $S_h$ under the rescaling
\[
 x=X_hX,\qquad y=Y_hY,\qquad U(X,Y)=u(X_hX,Y_hY)/h .
\]
The normalized section lies in $[-1,1]^2$ and contains a disc
of fixed radius whose center may depend on $h$.
Indeed, by reflection its closure contains
$(1,b)$ and $(-1,b)$ for some $b$. The two intercepts on
the $Y$-axis are at least one unit apart. One of them therefore
forms with $(\pm1,b)$ a triangle of base two and height at least
$1/2$.

The chain rule and \eqref{eq:marking} give
\[
 \det D^2U=\frac{X_h^2Y_h^2}{h^2}f(X_hX,Y_hY)
 \geq c a_h X^2,\qquad a_h=\frac{X_h^4Y_h^2}{h^2}.
\]

On the concentric half of the disc, the slopes of $U$ are
uniformly bounded by convexity and $0\leq U\leq1$. Since $DU$
is injective, by Alexandrov estimate, the integral of $\det D^2U$ there equals the area
of its gradient image, which is bounded. On the other hand,
the integral of $X^2$ over any disc of this fixed radius is
bounded below by a positive constant. This gives $a_h\leq C$. Taking square roots, we obtain \eqref{eq:width}. 

Note that since $D^2u$ is bounded, we have
$X_h,Y_h\geq c\sqrt h$, and hence $X_h\leq Ch^{1/4}$.

We next estimate the error in replacing the
density by $A_0 x^2$. For every integer $N\geq1$ we have
\begin{equation}\label{eq:model}
 e_h:=\frac1{X_h^2}\sup_{S_h}|f-A_0x^2|
 \leq C R_h+C_N\frac{R_h^{N+1}}{h}.
\end{equation}
In fact, at $(x,y)\in S_h$ write $(\xi,\eta)=\Psi(x,y)$. By
reflection and the $C^{1,1}$ bound for $\Psi$,
\[
 \xi=x\int_0^1\partial_x\Psi^1(tx,y)\dd t=x(1+O(R_h)),
 \qquad |(\xi,\eta)|\leq C R_h .
\]
Since $A(\xi,\eta)=A_0+O(R_h)$, $|Du|\leq C R_h$ and  
$k(\eta)\leq C_N|\eta|^{N+1}$, \eqref{eq:graph} gives
\[
 |f(x,y)-A_0x^2|\leq C R_h x^2+C_N R_h^{N+1}.
\]
Dividing by $X_h^2\geq ch$ proves \eqref{eq:model}.

\medskip
\noindent\emph{Step 2. Passing from $h$ to $h/2$.}\par\nopagebreak

Suppose $e_h\leq1$. Then $\det D^2U\leq Ca_h$ throughout
$\Omega_h$. Since $U=1$ on $\partial\Omega_h$ and
$\Omega_h\subset[-1,1]^2$, Alexandrov's maximum principle
\cite[Theorem 2.8]{F} applied to $U-1$ gives, for $U(z)\leq1/2$,
\[
 \tfrac14\leq (1-U(z))^2
 \leq C\dist(z,\partial\Omega_h)\int_{\Omega_h}\det D^2U
 \leq C a_h\dist(z,\partial\Omega_h).
\]

Taking $z=0$ gives $a_h\geq c$. Conversely $a_h\leq C$ shows
that $\{U\leq1/2\}$ stays a fixed distance $\epsilon>0$ from
$\partial\Omega_h$. Since $\Omega_h\subset[-1,1]^2$, this gives
\begin{equation}\label{eq:half}
 e_h\leq1\quad\Longrightarrow\quad
 c\leq a_h\leq C,\quad B_\epsilon(0)\subset\Omega_h,\quad
 R_{h/2}\leq(1-\epsilon)R_h .
\end{equation}
Here $\epsilon$ is independent of $N$.

Choose $\kappa_0<1/4$ so that $1-\epsilon\leq2^{-\kappa_0}$.
Fix $0<\kappa\leq\kappa_0$ and then take $N\kappa\geq1$.
Whenever $R_h\leq h^\kappa$ and $h\leq1$, we have $R_h^N\leq h$
and hence $e_h\leq C_\kappa h^\kappa$ by \eqref{eq:model}.
Choose the threshold for $h_0$ so that $C_\kappa h_0^\kappa\leq1$.
Starting with \eqref{eq:criterion}, we then have
\[
 R_{h_0/2}\leq(1-\epsilon)R_{h_0}\leq(h_0/2)^\kappa .
\]
Thus \eqref{eq:criterion} propagates to all $h_j=2^{-j}h_0$.

Write $S_j=S_{h_j}$, $X_j=X_{h_j}$, $Y_j=Y_{h_j}$, and put
\[
 q_j=\frac{h_j}{Y_j},\qquad B_j=\frac{Y_j^2}{h_j}=\frac{Y_j}{q_j}.
\]
By \eqref{eq:half} and $\frac12 S_j\subset S_{j+1}\subset S_j$,
\begin{equation}\label{eq:scales}
 X_j^2\sim q_j,\qquad \tfrac12 q_j\leq q_{j+1}\leq q_j,\qquad
 \sup_{S_j}|f-A_0x^2|\leq C q_j h_j^\kappa .
\end{equation}
Indeed, $a_{h_j}=(X_j^2/q_j)^2$ and $Y_j/2\leq Y_{j+1}\leq Y_j$.
The last inequality follows from the bound for $e_{h_j}$.
Moreover, for fixed $\delta>0$ sufficiently small, we have
\begin{equation}\label{eq:rect}
 [-\delta X_j,\delta X_j]\times[-\delta Y_j,\delta Y_j]
 \subset S_j\subset[-X_j,X_j]\times[-Y_j,Y_j].
\end{equation}

\medskip
\noindent\emph{Step 3. Comparing the sections with sets in the slope coordinates.}\par\nopagebreak

The two quantities $u_y$ and $x^2$ have the same scale $q_j$
in the interior of $S_j$. With $p=u_y$ we therefore put
\[
 s(x)=\tfrac12\sqrt{A_0}\,x^2,\qquad
 r(x,p)=(p^2+s(x)^2)^{1/2},\qquad R(x,y)=r(x,u_y(x,y)).
\]
We claim that for some $d>0$ independent of $j$,
\begin{equation}\label{eq:subsets}
 \{R\leq d q_j\}\subset S_j .
\end{equation}
Indeed, $r\leq d q_j$ implies
$|x|\leq C\sqrt d X_j\leq\delta X_j/2$ for small $d$.
By \eqref{eq:rect} and convexity, $u(x,0)\leq h_j/2$.
Let $y_-<0<y_+$ be the endpoints of the vertical chord of $S_j$
through $(x,0)$. Then
\[
 \pm u_y(x,y_\pm)\geq\frac{h_j-u(x,0)}{|y_\pm|}
        \geq\frac{h_j}{2Y_j}=\tfrac12 q_j .
\]
Taking $d<1/2$ proves \eqref{eq:subsets}. This also shows that
the entire set $\{r\leq d q_j\}$ in the $(x,p)$-plane lies in
the image of $S_j$: each such $p$ is attained strictly between
the two endpoints.

For a lower bound on the integral in the next step, consider
\[
 E_j=\{\delta X_j/8\leq x\leq\delta X_j/4,\quad
                         |y|\leq\delta Y_j/4\}.
\]
On $E_j$ we have $x^2\sim q_j$, and the vertical segment of
radius $\delta Y_j/2$ about each point lies in $S_j$. Hence
$|u_y|\leq 2h_j/(\delta Y_j)$ there. Decreasing $d$ if necessary,
we obtain constants $d<d_1<d_2$ such that
\begin{equation}\label{eq:strip}
 d_1 q_j\leq R\leq d_2 q_j\quad\text{on }E_j,\qquad
 |E_j|\sim X_jY_j .
\end{equation}

\medskip
\noindent\emph{Step 4. The adjoint identity at the scale $q_j$.}\par\nopagebreak
Since $(s')^2=A_0x^2$ and $ss''=A_0x^2/2$, the first two terms
of $D$ in \eqref{eq:radialtest} add up to
\[
 A_0x^2\left(\omega'(r)+\frac{3}{2r}\omega(r)\right).
\]
This suggests taking $\omega(r)=r^{-3/2}$. By \eqref{eq:adjoint},
in the original coordinates we obtain
\begin{equation}\label{eq:power}
 0=\int\left[
 \chi'(R)R^{-3/2}(r_x^2+f r_p^2)
 +\chi(R)(f-A_0x^2)\partial_p(r^{-3/2}r_p)
 \right]\dd x\dd y .
\end{equation}
The derivatives of $r$ are evaluated at $(x,u_y)$ after
differentiation. By \eqref{eq:marking} and $r_x^2+A_0x^2r_p^2=A_0x^2$,
\begin{equation}\label{eq:powerterms}
 r_x^2+fr_p^2\geq cx^2,\qquad
 \partial_p(r^{-3/2}r_p)
 =r^{-5/2}\left(1-\frac{5p^2}{2r^2}\right).
\end{equation}

Take smooth cutoffs $0\leq\eta,\zeta\leq1$ on $[0,\infty)$.
Let $\eta$ be nonincreasing, equal to one on $[0,d/2]$ and
zero on $[d,\infty)$. Let $\zeta$ be nondecreasing, zero on
$[0,d]$ and one on $[2d_2,\infty)$, with $\zeta'\geq c>0$ on
$[d_1,d_2]$. If $2d_2 q_j<d q_0/2$, take
\[
 \chi(r)=\eta(r/q_0)\zeta(r/q_j).
\]
By Step 3 the test function is supported in the slope chart.
The two terms of $\chi'$ have disjoint supports. The inner
one gives a nonnegative contribution to \eqref{eq:power}.
Integrating over $E_j$ alone and using \eqref{eq:strip} and
\eqref{eq:powerterms}, we bound it from below by
\[
 c q_j^{-5/2}\int_{E_j}x^2\dd x\dd y
 \geq c' q_j^{-5/2} X_j^3Y_j\geq c''B_j .
\]
On the outer transition region we have $R\sim q_0$ and
$r_x^2+fr_p^2\leq Cq_0$ by \eqref{eq:subsets} and \eqref{eq:scales}.
Its contribution in absolute value is therefore at most
$Cq_0^{-5/2}q_0 |S_0|\leq C B_0$.

It remains to estimate the second term of \eqref{eq:power}.
The annuli
\[
 d q_{k+1}<R\leq d q_k,\qquad 0\leq k<j ,
\]
cover the set where $\chi(R)\ne0$. Each is contained in $S_k$
and on it $R\sim q_k$, since $q_{k+1}\geq q_k/2$. Thus the
integral of the absolute value over this annulus is at most
\[
 C q_k^{-5/2}(q_k h_k^\kappa) X_kY_k
 \leq C h_k^\kappa B_k
\]
by \eqref{eq:scales} and \eqref{eq:powerterms}. We conclude that
\begin{equation}\label{eq:iteration}
 B_j\leq C_0 B_0+C_1\sum_{k<j}h_k^\kappa B_k .
\end{equation}
This also holds if $2d_2q_j\geq d q_0/2$, for then
$B_j=h_j/q_j^2\leq(4d_2/d)^2 B_0$.

Denote the right hand side of \eqref{eq:iteration} by $M_j$.
Since $M_{j+1}\leq(1+C_1 h_j^\kappa)M_j$, we get
\[
 B_j\leq C_0 B_0\exp\left(C_1\sum_{k\geq0} h_k^\kappa\right)
 \leq C_\kappa B_0 .
\]
Taylor expansion at zero along the longer intercept now gives
\[
 \tfrac12u_{yy}(0)=\lim_{j\to\infty}\frac{h_j}{Y_j^2}
                  \geq (C_\kappa B_0)^{-1}>0 .
\]
Finally, if $u_{yy}(0)=0$, fix $\alpha>0$ and take
$0<\kappa<\min\{\kappa_0,\alpha\}$. For every sufficiently
small $h$, $R_h>h^\kappa$ while $X_h\leq Ch^{1/4}=o(h^\kappa)$.
Hence $Y_h>h^\kappa$, proving the last assertion.
\end{proof}

\subsection{The two intercepts on the reflection axis}
We now estimate the two intercepts separately. Throughout this
argument the upper and lower signs refer to $y>0$ and $y<0$,
respectively, with the same choice of sign in each formula. Put
\[
 Q_\pm(t)=\int_0^t(t-\tau)k(\pm\tau)\dd\tau,\qquad
 \beta_+=1,\quad \beta_-=3 .
\]
Thus $k(\pm t)=\exp(-1/t^{\beta_\pm})$ for $t>0$. Note that $Q$ is obtained from $k$ by integrating twice.

\begin{lemma}\label{lem:moments}
If $D^2u(0)=0$, then for each choice of sign and all sufficiently
small $h$,
\begin{equation}\label{eq:mom}
 chY_h\leq Q_\pm(T_\pm(h))\leq Ch,\qquad
 Y_h\geq c(\log(1/h))^{-1/3}.
\end{equation}
Here $Y_h=\max\{T_+(h),T_-(h)\}$ in both lower bounds.
\end{lemma}
\begin{proof}

On the axis we have $u_{xy}=0$. Also $\Psi^2(0,\pm t)$ has
the same sign as $\pm t$ and absolute value at least $t$. Since
$k(\pm t)$ is increasing for $t>0$, we obtain
\[
 k(\pm t)\leq f(0,\pm t)=u_{xx}(0,\pm t)u_{yy}(0,\pm t)
          \leq C u_{yy}(0,\pm t).
\]
Integrating twice gives the upper bound in \eqref{eq:mom}.

For the lower bound we fix a sign and write $T=T_\pm(h)$,
$M(t)=u(0,\pm t)$. We allow $t$ to be negative. The reason is
that when $T$ is much smaller than $Y_h$, we will use a chord
which goes across the origin.

\medskip
\noindent\emph{Step 1. An estimate for the distance to a chord.}\par\nopagebreak

Suppose $M\leq h$ on $[a,T]$ and the chord of $M$ over this
interval lies at least $h/4$ above $M$ at some $t_*\in(a,T)$.
We claim that
\begin{equation}\label{eq:chord}
 h^2\leq C X_h^2\int_a^T(T-t)k(\pm t)\dd t
                  +C X_h^4(T-a)^2 .
\end{equation}
To prove this, take the partial Legendre transform in $x$,
\[
 v(p,y)=p\,x(p,y)-u(x(p,y),y),\qquad u_x(x(p,y),y)=p .
\]
For $y=\pm t$, $a\leq t\leq T$, and $|p|\leq P=h/(16X_h)$,
this maximum of $px-u(x,y)$ is attained in $S_{2h}$. Indeed,
$\frac12 S_{2h}\subset S_h$ gives $|px|\leq h/8$ on
$\overline S_{2h}$. The value at $x=0$ is at least $-h$ and
those at the two endpoints of the horizontal segment are at
most $h/8-2h$. Since $u(0,y)=\min_x u(x,y)$, we obtain
\[
 M(t)-h/8\leq w_p(t):=-v(p,\pm t)\leq M(t).
\]
It follows by linear interpolation that the chord of $w_p$
lies at least $h/8$ above $w_p(t_*)$ at $t_*$.

Fix $p\ne0$. Even if the interval contains zero, the maximizing
point never equals the origin. By \eqref{eq:leg} and
\eqref{eq:legpde}, with $x$ and $y$ interchanged,
\[
 v_p=x,\qquad v_{pp}=x_p=\frac1{u_{xx}},\qquad
 w_p''(t)=-v_{yy}(p,\pm t)=f(x(p,\pm t),\pm t)x_p(p,\pm t)\geq0 .
\]
Subtract the tangent line to $w_p$ at $a$. The resulting function
is nonnegative and vanishes at $a$. Its chord at $t_*$ is
therefore at most its value at $T$. Hence
\[
 \frac h8\leq w_p(T)-w_p(a)-(T-a)w_p'(a)
       =\int_a^T(T-t)f(x(p,\pm t),\pm t)x_p(p,\pm t)\dd t .
\]
Integrate in $p$ over $[-P,P]$, omitting $p=0$. At fixed $t$
we have $x_p\dd p=\dd x$, and the image lies in $|x|\leq2X_h$.
By \eqref{eq:marking} on $S_{2h}$ and $X_h^2\geq ch$,
\[
 \frac{h^2}{64X_h}
 \leq \int_a^T (T-t)\int_{-P}^P f(x(p,\pm t),\pm t)x_p\dd p\dd t
 \leq C X_h\int_a^T (T-t)\big(X_h^2+k(\pm t)\big)\dd t .
\]
This proves \eqref{eq:chord}. The change of variables can first
be made on the two intervals $0<|p|<P$ separately, since all
the integrands are nonnegative.

\medskip
\noindent\emph{Step 2. The choice of the chord.}\par\nopagebreak

Fix $\varepsilon\in(0,1/4)$ to be chosen small. We first prove
$Q_\pm(T)\geq chY_h$ if either of the following holds:
\begin{equation}\label{eq:shortdrop}
 T_\pm(h/2)\geq(1-\varepsilon)T\qquad\text{or}\qquad
 T\leq\varepsilon Y_h .
\end{equation}
In the first case take $a=(1-4\varepsilon)T$ and
$t_*=(1-\varepsilon)T$. Since $t_*=\frac14 a+\frac34 T$,
\[
 \tfrac14 M(a)+\tfrac34 M(T)-M(t_*)\geq\tfrac34h-\tfrac12h
 =\tfrac14h .
\]
See Figure~\ref{fig:chord}. The integral in \eqref{eq:chord}
is bounded by $Q_\pm(T)$.

\begin{figure}[htbp]
\centering
\begin{tikzpicture}[sketch]
 \draw[axisline] (-.35,0)--(8.9,0) node[right] {$t$};
 \draw[axisline] (0,-.13)--(0,3.13);
 \draw[guide] (0,1.4) node[left] {$h/2$}--(6,1.4);
 \draw[guide] (0,1.75) node[left] {$5h/8$}--(6,1.75);
 \draw[guide] (0,2.8) node[left] {$h$}--(8,2.8)--(8,0);
 \draw[guide] (6,0)--(6,2.10);
 \draw[outline] (0,.23) .. controls (3.7,.24) and (5.1,.6) .. (6,1.19)
    .. controls (6.9,1.78) and (7.48,2.21) .. (8,2.67);
 \draw[accent] (0,.23)--(8,2.67);
 \draw[<->,markink,line width=.8pt] (6,1.19)--(6,2.06);
 \fill[curveink] (0,.23) circle (1.55pt) (8,2.67) circle (1.55pt)
     (6,1.19) circle (1.45pt);
 \fill[markink] (6,2.06) circle (1.45pt);
 \node[below] at (0,0) {$a$};
 \node[below] at (6,0) {$(1-\varepsilon)T$};
 \node[below] at (8,0) {$T$};
 \node[curveink] at (3.4,.88) {$w_p(t)$};
\end{tikzpicture}
\caption{At $t=(1-\varepsilon)T$, three quarters of the way
from $a$ to $T$, the chord lies at least $h/8$ above
$w_p(t)$ for every $|p|\le h/(16X_h)$.}
\label{fig:chord}
\end{figure}
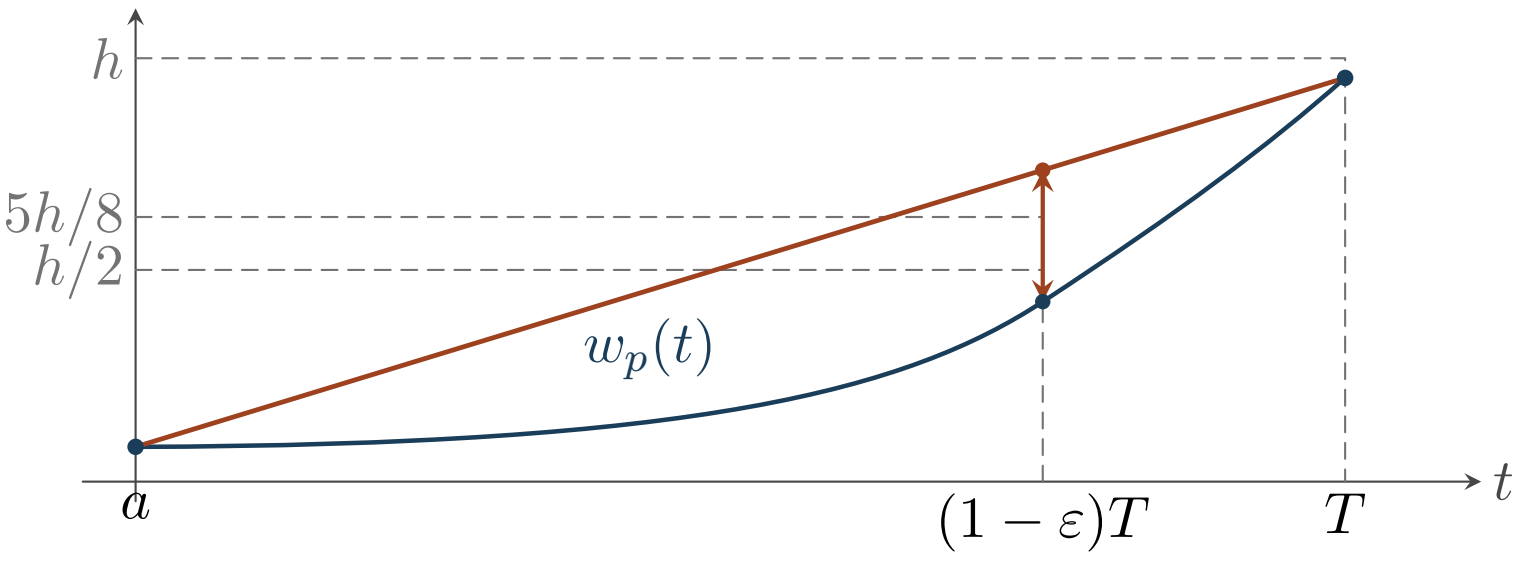

In the second case take $a=-T$ and $t_*=0$. The opposite
intercept is $Y_h$, so $M\leq h$ on $[-T,T]$. The chord at
zero has height at least $h/2$, while $M(0)=0$. We need only
estimate the part of the integral in \eqref{eq:chord} over
$[-T,0]$. Since $2T\leq Y_h/2$, our upper bound gives
\[
 Ch\geq Q_\mp(Y_h)\geq
 \int_{2T}^{Y_h}(Y_h-t)k(\mp t)\dd t
 \geq \tfrac18 Y_h^2 k(\mp 2T).
\]
Note that $k(\mp T)=k(\mp 2T)^{2^{\beta_\mp}}\leq k(\mp 2T)^2$.
It follows that
\[
 \int_{-T}^0(T-t)k(\pm t)\dd t
 \leq 2T^2 k(\mp T)\leq C\frac{h^2}{Y_h^2}=o(hY_h),
\]
where the last equality follows from Lemma~\ref{lem:geometry}.

In both cases $T-a\leq4\varepsilon Y_h$. By \eqref{eq:width},
$X_h^2Y_h\leq Ch$. Thus \eqref{eq:chord} gives
\[
 h^2\leq C X_h^2 Q_\pm(T)+o(h^2)+C\varepsilon^2 h^2 .
\]
Choosing first $\varepsilon$ and then $h$ small, we get
$Q_\pm(T)\geq c h^2/X_h^2\geq chY_h$. This explains why the
longer intercept enters both lower bounds.

\medskip
\noindent\emph{Step 3. Passage to all heights.}\par\nopagebreak

Given $h$ small, put $h_j=2^{-j}h$. If neither condition in
\eqref{eq:shortdrop} held at any $h_j$, we would have
\[
 \varepsilon Y_{h_j}< T_\pm(h_j)\leq(1-\varepsilon)^j T_\pm(h),
\]
contrary to Lemma~\ref{lem:geometry}. At the first height for
which \eqref{eq:shortdrop} holds we can apply Step 2.

To return to the original height, note that
$k(\pm(1-\varepsilon)t)/k(\pm t)\to0$ as $t\downarrow0$.
Thus for all small $t$,
\[
 Q_\pm((1-\varepsilon)t)
 =(1-\varepsilon)^2\int_0^t(t-\tau)k(\pm(1-\varepsilon)\tau)\dd\tau
 \leq\tfrac14 Q_\pm(t).
\]
Whenever \eqref{eq:shortdrop} fails at height $h$, the lower
bound at $h/2$ therefore gives
\[
 Q_\pm(T_\pm(h))\geq4 Q_\pm(T_\pm(h/2))
       \geq4c\,\frac h2 Y_{h/2}\geq chY_h .
\]
We used $\frac12 S_h\subset S_{h/2}$ in the last inequality.
Since the constant is unchanged, the iteration proves the
lower bound at every sufficiently small height.

Finally, applying the lower bound on the negative half-axis
and using $Y_h\geq c\sqrt h$, we find
\[
 c' h^{3/2}\leq chY_h\leq Q_-(T_-(h))
 \leq \tfrac12 T_-(h)^2 e^{-1/T_-(h)^3}.
\]
Taking logarithms gives $1/T_-(h)^3\leq C\log(1/h)$.
Since $Y_h\geq T_-(h)$, this proves the lemma.
\end{proof}

\subsection{The adjoint equation and the proof of Proposition~\ref{prop:nonflat}}

We use the same partial Legendre transform $v$ as in the proof
of Lemma~\ref{lem:moments}. This time we keep the slope $p$ as
one of the variables. Write
\[
 \rho(p,y)=v_{pp}(p,y)=\frac{1}{u_{xx}(x(p,y),y)},\qquad
 \tilde f(p,y)=f(x(p,y),y).
\]
The map $(x,y)\mapsto(p,y)$ is a homeomorphism near the origin since
$u_x$ is strictly increasing in $x$ and vanishes at $x=0$. It is
a diffeomorphism away from the origin. Thus $v$ is continuous near the origin,
and off origin we have
\[
 v_{yy}=-\tilde f\rho,\qquad \rho\dd p\dd y=\dd x\dd y .
\]
We will use \eqref{eq:adjoint} and \eqref{eq:radialtest}
with $x$ and $y$ interchanged.

\begin{proof}[Proof of Proposition~\ref{prop:nonflat}]
Since $K(q)=0$, it suffices to exclude $D^2u(0)=0$. Suppose
otherwise. Then $\rho$ tends to infinity at the origin. We will
use \eqref{eq:adjoint} to show that its average stays bounded
on a sequence of arcs shrinking to the origin.

\medskip
\noindent\emph{Step 1. The error in replacing $\tilde f$ by $k$.}\par\nopagebreak

For the operator $\partial_{yy}+k(y)\partial_{pp}$, put
\[
 s=s(y)=\int_0^y\sqrt{k(\tau)}\dd\tau,\qquad
 r=r(p,y)=\sqrt{p^2+s(y)^2},\qquad R(x,y)=r(u_x(x,y),y).
\]
The choice of $s$ makes the coefficients of the two pure second
derivatives equal in $(p,s)$ coordinates. We use $(p,y)$ for
differentiation, so that $r_y$ is always taken at fixed $p$.
Since $s$ is strictly increasing, small closed discs in the
$(p,s)$-plane correspond to compact neighborhoods of the origin
in the graph.

We claim that for all sufficiently small $a>0$,
\begin{equation}\label{eq:box}
 |\{R\leq a\}|\leq Ca,\qquad
 \sup_{\{R\leq a\}}|f(x,y)-k(y)|
       \leq C a^2(\log(1/a))^{2/3}.
\end{equation}
The key observation is that at every point with $h=u(x,y)>0$,
\[
                     hY_h\leq C R(x,y)^2 .
\]
Indeed, if $u(0,y)\geq h/2$, then $|y|\geq T_\pm(h/2)$ for
the corresponding sign. Since $s s''\geq0$, we have
$(s^2)''=2k+2s s''\geq2k$, and hence $s(y)^2\geq2Q_\pm(|y|)$.
By \eqref{eq:mom} and $Y_{h/2}\geq Y_h/2$,
\[
 s(y)^2\geq2Q_\pm(T_\pm(h/2))\geq chY_h .
\]
If $u(0,y)<h/2$, convexity in $x$ and \eqref{eq:width} give
\[
 \frac h2\leq u(x,y)-u(0,y)\leq x u_x(x,y)
        \leq X_h|p|\leq C\sqrt{h/Y_h}\,|p| ,
\]
so $p^2\geq chY_h$.

Thus $hY_h\leq C R(x,y)^2$ at every point with $h=u(x,y)>0$.
Choose $H$ by
\[
 H Y_H=M a^2
\]
with $M>C$ fixed. This is possible since each intercept is
continuous and increasing with the height. Consequently
$\{R\leq a\}\subset S_H$. As $Y_H$ is bounded, $H\geq c a^2$,
so \eqref{eq:mom} gives $Y_H\geq c(\log(1/a))^{-1/3}$.
By \eqref{eq:width},
\[
 |\{R\leq a\}|\leq4X_HY_H\leq C\sqrt{H Y_H}\leq Ca,\qquad
 X_H^2\leq C H/Y_H\leq C a^2(\log(1/a))^{2/3}.
\]
Now \eqref{eq:marking} gives $|f-k|\leq C(x^2+H)\leq C X_H^2$
on $S_H$, proving \eqref{eq:box}.

\medskip
\noindent\emph{Step 2. The choice of the test function.}\par\nopagebreak

Apply \eqref{eq:radialtest} with $g=(s')^2=k$ and $0\leq\chi\leq1$.
We will choose $\omega$ so that $D$ is nonnegative when
$\tilde f$ is replaced by $k$.
Writing $b(y)=s(y)s''(y)/s'(y)^2$ for $y\ne0$, we obtain
\begin{equation}\label{eq:radial}
 D
 = k(y)\left(\omega'(r)+\frac{1+b(y)}{r}\omega(r)\right)
   +(\tilde f-k(y))\,\partial_p(\omega r_p).
\end{equation}

On the positive $s$-axis we have $p=0$ and $r=s(y)$.
There the first term on the right of \eqref{eq:radial} reduces to
\[
 \frac{1}{s(y)}\frac{\mathrm d}{\mathrm dy}
 \bigl[s(y)s'(y)\omega(s(y))\bigr].
\]
We make this term zero by setting
\[
 \omega(s(y))=\frac{1}{s(y)s'(y)}\qquad (y>0).
\]
Since $s'(y)>0$ for $y>0$, this defines a smooth weight at
every sufficiently small positive radius. Logarithmic
differentiation gives
\[
 \frac{s(y)\omega'(s(y))}{\omega(s(y))}=-1-b(y)
 \qquad (y>0).
\]

To prove nonnegativity of the first term in \eqref{eq:radial}
at a general point, we need only show that
\[
 \frac{r\omega'(r)}{\omega(r)}\geq-1-b(y),
 \qquad r=\sqrt{p^2+s(y)^2}.
\]
Write $\beta=1$ for $y>0$ and $\beta=3$ for $y<0$.
Substituting $\tau=|y|(1+2|y|^\beta z)^{-1/\beta}$ in the
integral for $|s(y)|$ gives
\[
 b(y)=\frac{\beta\,|s(y)|}{2|y|^{\beta+1}s'(y)}
     =\int_0^\infty\frac{e^{-z}}{(1+2|y|^\beta z)^{1+1/\beta}}\dd z .
\]
Thus $0<b\leq1$, with $b(0)=1$ by continuity. On the positive
half-axis $b$ decreases and $s$ increases. It follows from the
formula for the logarithmic derivative of $\omega$ that
\[
 a\longmapsto \frac{a\omega'(a)}{\omega(a)}
 \quad\text{is increasing and takes values in }[-2,-1].
\]
For $y>0$ the desired inequality follows at once from
$r\geq s(y)$ and equality on the positive $s$-axis.

For $y<0$ we compare $y$ with $|y|^3$ on the positive
half-axis. The two profiles in \eqref{eq:profiles} give
\[
 s(|y|^3)=\int_0^{|y|}3\tau^2e^{-1/(2\tau^3)}\dd\tau
 \leq |s(y)|\leq r ,
\]
since $3\tau^2\leq1$ for small $\tau$. In the integral formulas
for $b(y)$ and $b(|y|^3)$, the denominators have the same
base and exponents $4/3$ and $2$, respectively. Hence
$b(y)\geq b(|y|^3)$, and the same monotonicity gives
\[
 \frac{r\omega'(r)}{\omega(r)}
 \geq -1-b(|y|^3)\geq-1-b(y).
\]
At $y=0$ the first term in \eqref{eq:radial} vanishes since
$k(0)=0$.

\medskip
\noindent\emph{Step 3. An integral bound independent of the inner radius.}\par\nopagebreak

On the positive axis, $s(y)=2y^2 e^{-1/(2y)}b(y)$ and
$b(y)\to1$ as $y\downarrow0$. Thus
\[
 \log\frac1{s(y)}=\frac{1+o(1)}{2y},\qquad
 s(y)^2\omega(s(y))=\frac{s(y)}{s'(y)}=2y^2 b(y).
\]
As $s(y)$ ranges over all small positive radii, this bounds
$\omega$ at $r=r(p,y)$. Together with $|r_p|\leq1$,
$r_{pp}=s^2/r^3$ and $|r\omega'|\leq2\omega$, we obtain
\[
 \omega(r)\leq\frac{C}{r^2\log^2(1/r)},\qquad
 |\partial_p(\omega r_p)|\leq |\omega'|+\omega/r\leq 3\omega/r .
\]

In particular, we have gained two powers of $\log(1/r)$ by
using the positive half-axis in the definition of $\omega$.
By \eqref{eq:radial} and \eqref{eq:box},
\[
 D\geq-\frac{C|\tilde f-k(y)|}{r^3\log^2(1/r)}
    \geq-\frac{C}{r(\log(1/r))^{4/3}}.
\]
To integrate this inequality, recall that $\rho\dd p\dd y=\dd x\dd y$.
Thus, writing $D_-=\max\{-D,0\}$, we have
\[
 \int_{2^{-j-1}<r\leq2^{-j}}D_-\,\rho\dd p\dd y
 \leq\frac{C2^j}{j^{4/3}}\,|\{R\leq2^{-j}\}|
 \leq\frac{C}{j^{4/3}} .
\]
Summing over $j$ and using \eqref{eq:adjoint} and \eqref{eq:radialtest},
we obtain
\begin{equation}\label{eq:sum}
 \int\chi'(r)\omega(r)(r_y^2+\tilde f r_p^2)\rho\dd p\dd y
 =-\int\chi(r) D\rho\dd p\dd y\leq C .
\end{equation}
Here $C$ is independent of $\chi$ with support in $(0,2a)$,
where $a>0$ is fixed and sufficiently small.

\medskip
\noindent\emph{Step 4. The average on the upper arc.}\par\nopagebreak

For $0<2\varepsilon<a$, choose $\chi$ to be zero on
$[0,\varepsilon]$, increasing to one on $[\varepsilon,2\varepsilon]$,
equal to one on $[2\varepsilon,a]$, and decreasing to zero before
$2a$. We keep the outer cutoff fixed. Its contribution to
\eqref{eq:sum} is bounded independently of $\varepsilon$, since
$\rho$ is smooth off zero. On the inner annulus the integrand is
nonnegative. We restrict to the part where $y>0$, $|p|\leq r/2$,
and keep only the $r_y^2$ term.

\begin{figure}[htbp]
\centering
\begin{tikzpicture}[sketch]
 \begin{scope}[scale=1.02]
  \path[fill=curveink!8] (0:2.15) arc(0:180:2.15) --
   (180:1.075) arc (180:0:1.075) -- cycle;
  \path[fill=markink!17] (60:2.15) arc(60:120:2.15) --
   (120:1.075) arc(120:60:1.075) -- cycle;
  \draw[outline] (0:2.15) arc(0:180:2.15);
  \draw[outline] (0:1.075) arc(0:180:1.075);
  \foreach \ang in {60,120}{
   \draw[markink,dashed,thin] (0,0)--(\ang:1.075);
   \draw[accent] (\ang:1.075)--(\ang:2.15);
  }
  \draw[accent] (60:1.62) arc(60:120:1.62);
  \draw[axisline] (-2.49,0)--(2.64,0) node[right] {$p$};
  \draw[axisline] (0,-.16)--(0,2.69) node[above] {$s$};
  \node[below left] at (0,0) {$0$};
  \node[below] at (1.075,0) {$\varepsilon$};
  \node[below] at (2.15,0) {$2\varepsilon$};
  \draw[markink,thin] (.43,1.56)--(1.44,2.35) node[above] {$|p|\leq t/2$};
  \draw[curveink,thin] (-.95,.5)--(-2.15,1.08) node[left] {$r=\varepsilon$};
  \draw[curveink,thin] (-1.39,1.64)--(-1.96,2.21) node[above] {$r=2\varepsilon$};
 \end{scope}
 \begin{scope}[xshift=39mm]
  \fill[markink!14] (.72,0) rectangle (1.44,1.87);
  \fill[curveink!9] (2.8,0) rectangle (5.6,1.87);
  \draw[guide] (0,1.87)--(5.6,1.87)--(5.6,0);
  \foreach \x in {.72,1.44,2.8}\draw[guide] (\x,0)--(\x,1.87);
  \draw[axisline] (-.15,0)--(6.06,0) node[right] {$t$};
  \draw[axisline] (0,-.17)--(0,2.65) node[above] {$\chi(t)$};
  \node[left] at (0,1.87) {$1$};
  \node[below left] at (0,0) {$0$};
  \foreach \x/\n in {.72/\varepsilon,1.44/2\varepsilon,2.8/a,5.6/2a}
     \node[below] at (\x,0) {$\n$};
  \draw[accent,line width=1.2pt] (.72,0) .. controls (1.09,0) and
     (1.07,1.87) .. (1.44,1.87);
  \draw[outline,line width=1.2pt] (1.44,1.87)--(2.8,1.87)
     .. controls (4.16,1.87) and (4.22,0) .. (5.6,0);
 \end{scope}
\end{tikzpicture}
\caption{On the left, the arc $r=t$, $s>0$, $|p|\leq t/2$ for
$\varepsilon<t<2\varepsilon$. On the right, the two intervals
on which $\chi'$ is supported. Only the first moves towards zero.}
\label{fig:annular-test}
\end{figure}
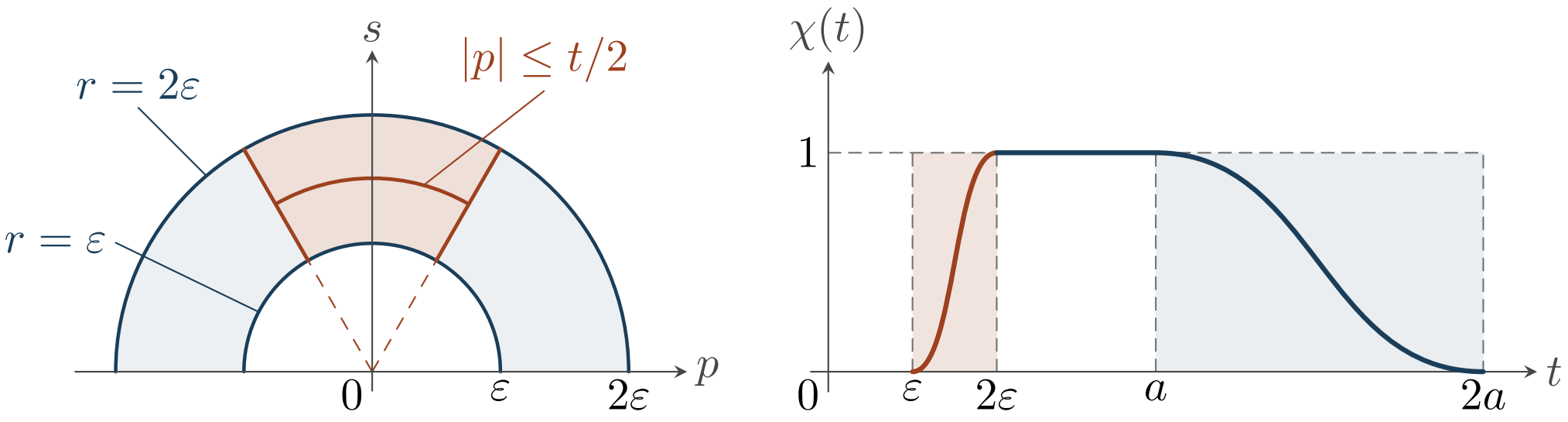

For fixed $p$ change variables from $y$ to $t=r(p,y)$ on the
positive half-axis. Since $r_y=ss'/t>0$ there, we get
\[
 \int_\varepsilon^{2\varepsilon}\chi'(t)
 \int_{-t/2}^{t/2}\omega(t) r_y\,\rho(p,y(p,t))\dd p\dd t\leq C,
 \qquad s(y(p,t))=\sqrt{t^2-p^2}.
\]
By Step 2, $t\omega'(t)/\omega(t)\geq-2$, so $t^2\omega(t)$
is nondecreasing. On the arc we have $0<s\leq t$ and hence
\[
 t^2\omega(t)\geq s^2\omega(s)=\frac{s}{s'},\qquad
 \omega(t) r_y\geq\frac{s^2}{t^3}
 =\frac{t^2-p^2}{t^3}\geq\frac{3}{4t}.
\]
Thus the average $A(t)$ satisfies
\[
 \int_\varepsilon^{2\varepsilon}\chi'(t)A(t)\dd t\leq C,\qquad
 A(t)=\frac1t\int_{-t/2}^{t/2}\rho(p,y(p,t))\dd p .
\]

Since $\chi'\geq0$ on $[\varepsilon,2\varepsilon]$ and its
integral there is one, some $t\in[\varepsilon,2\varepsilon]$
satisfies $A(t)\leq C$. But the arcs in Figure~\ref{fig:annular-test}
shrink to zero. As $u_{xx}(0)=0$, $\rho$ tends uniformly to
infinity on these arcs. This contradiction proves the proposition.
\end{proof}

\section{The global argument and the construction of the metric}\label{sec:global}

\begin{figure}[htbp]
\centering
\begin{tikzpicture}[sketch]
 \begin{scope}[x={(1.03cm,-.55cm)},y={(.69cm,.8cm)},z={(0cm,.84cm)}]
 \foreach \v in {-1.28,-.96,...,1.28}{
   \draw[curveink!45,thin,domain=-1.3:1.3,samples=35,variable=\t]
      plot (\t,\v,{.5*\t*\t});
   \draw[curveink!45,thin] (\v,-1.3,{.5*\v*\v})--(\v,1.3,{.5*\v*\v});}
 \foreach \v in {-1.3,1.3}{
  \draw[outline,domain=-1.3:1.3,samples=35,variable=\t] plot (\t,\v,{.5*\t*\t});
  \draw[outline] (\v,-1.3,.845)--(\v,1.3,.845);}
 \draw[accent,very thick,domain=-1.3:1.3,samples=35,variable=\t]
       plot (\t,0,{.5*\t*\t}) node[right] {$x$};
 \draw[black,thick] (0,-1.3,0)--(0,1.3,0) node[above] {$y$};
 \fill (0,0,0) circle(1.4pt) node[below] {$q$};
 \end{scope}
 \begin{scope}[shift={(5.01,-.48)}]
  \draw[axisline] (-.28,0)--(2.44,0) node[right] {$\kappa_x$};
  \draw[axisline] (0,-.25)--(0,2.23) node[above] {$\kappa_y$};
  \draw[accent,line width=1.4pt] (.105,0)--(2.12,0);
  \draw[accent,line width=1.4pt] (0,.105)--(0,2.04);
  \draw[fill=white] (0,0) circle(2.45pt);
  \fill[markink] (1.58,0) circle(1.8pt) node[above] {$(1,0)$};
  \fill[markink] (0,1.58) circle(1.8pt) node[right] {$(0,1)$};
 \end{scope}
 \begin{scope}[shift={(10.8,0)},x={(1.03cm,-.55cm)},y={(.69cm,.8cm)},z={(0cm,.84cm)}]
 \foreach \v in {-1.28,-.96,...,1.28}{
   \draw[curveink!45,thin,domain=-1.3:1.3,samples=35,variable=\t]
      plot (\v,\t,{.5*\t*\t});
   \draw[curveink!45,thin] (-1.3,\v,{.5*\v*\v})--(1.3,\v,{.5*\v*\v});}
 \foreach \v in {-1.3,1.3}{
  \draw[outline,domain=-1.3:1.3,samples=35,variable=\t] plot (\v,\t,{.5*\t*\t});
  \draw[outline] (-1.3,\v,.845)--(1.3,\v,.845);}
 \draw[black,thick] (-1.3,0,0)--(1.3,0,0) node[right] {$x$};
 \draw[accent,very thick,domain=-1.3:1.3,samples=35,variable=\t]
       plot (0,\t,{.5*\t*\t}) node[above] {$y$};
 \fill (0,0,0) circle(1.4pt) node[below] {$q$};
 \end{scope}
 \node at (0,-1.72) {$z=x^2/2$};
 \node at (10.8,-1.72) {$z=y^2/2$};
\end{tikzpicture}
\caption{The quadratic parts at the two ends of the path.
The middle picture shows the possible pairs of normal curvatures
at $q$. The Gauss equation puts the pair on the axes and
Proposition~\ref{prop:nonflat} excludes the origin.}
\label{fig:directions}
\end{figure}
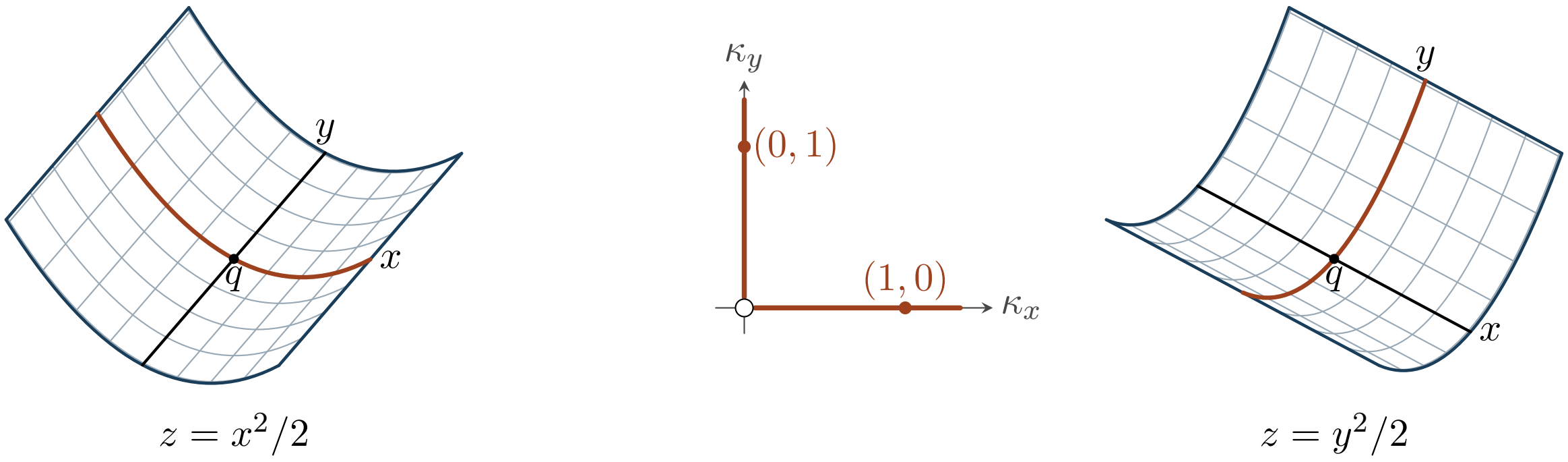

The reflection leaves only two possible directions in which
the surface can bend at $q$. Indeed, the Gauss equation and
Proposition~\ref{prop:nonflat} imply that the quadratic part of
the height is either $a x^2/2$ or $b y^2/2$, with $a,b>0$
in the respective cases. The two surfaces in
Figure~\ref{fig:directions} are the corresponding cylinders.
We shall realize both possibilities with the same prescribed
curvature along the fixed geodesic.

If the curvatures at $q$ varied continuously, the middle picture
would already give a contradiction. We shall only prove that
the choice of axis is locally constant as long as all the
embeddings are $C^2$. The construction of the family must preserve
both the reflection and the hypotheses of Proposition~\ref{prop:nonflat}.

\subsection{Construction of the two end metrics}\label{subsec:path}

We return to the function $k$ in \eqref{eq:profiles}. Our first
task is to realize the same curvature $k$ along two fixed geodesics
so that the second fundamental forms at $q$ are respectively
$\operatorname{diag}(1,0)$ and $\operatorname{diag}(0,1)$.
For this purpose it is convenient to use arclength from the
beginning.

\medskip
\noindent\emph{Step 1. Prescribing the Gauss curvature on the axis.}\par\nopagebreak

Consider a graph, even in $x$, of the form
\[
 u(x,y)=Y(y)+\tfrac12 B(y)x^2+O(x^4).
\]
Its intersection with $x=0$ is a geodesic. Write this curve as
$(0,y(s),z(s))$, where $s$ is signed arclength,
$y(0)=z(0)=z'(0)=0$ and $y'>0$. Put $b(s)=B(y(s))$. From
$Y(y(s))=z(s)$ and $(y')^2+(z')^2=1$ we obtain
\[
 Y'(y(s))=\frac{z'}{y'},\qquad
 Y''(y(s))=\frac{z''y'-z'y''}{(y')^3}
           =\frac{z''}{(y')^4}.
\]
On the axis $u_{xy}=0$ and $1+|Du|^2=1/(y')^2$. Thus
\eqref{eq:graph} reduces to
\begin{equation}\label{eq:axisK}
 K(0,y(s))=\frac{B(y(s))Y''(y(s))}{(1+Y'(y(s))^2)^2}
          = b(s)z''(s).
\end{equation}
We can now prescribe the two factors separately. Take
\[
 \begin{array}{c|cc}
   i & b_i(s) & z_i''(s)\\ \hline
   0 & 1+s^2 & k(s)/(1+s^2)\\[2pt]
   1 & k(s) & 1
 \end{array}
\]
and integrate twice to find $z_i$, with $z_i(0)=z_i'(0)=0$.
Then
\[
 y_i(s)=\int_0^s\sqrt{1-z_i'(\tau)^2}\dd\tau,\qquad
 Y_i(y_i(s))=z_i(s),\qquad B_i(y_i(s))=b_i(s).
\]
These formulas define smooth functions near zero since $y_i'(0)=1$.
By \eqref{eq:axisK} the two curvatures agree as functions of
arclength, even though the two planar curves are different.

\medskip
\noindent\emph{Step 2. Positive curvature off the origin.}\par\nopagebreak

Take
\[
 u_0(x,y)=Y_0(y)+\tfrac12 B_0(y)x^2,\qquad
 u_1(x,y)=Y_1(y)+\tfrac12 B_1(y)x^2+\tfrac1{12}x^4 .
\]
The term $s^2$ in $b_0$ and the last term in $u_1$ have the
same purpose. Indeed, $B_0'(0)=0$, $B_0''(0)=2$, $B_1$ vanishes
to infinite order at zero, and $Y_0''(0)=0$, $Y_1''(0)=1$. Thus
\[
 D^2u_0(x,0)=\operatorname{diag}(1,x^2),\qquad
 D^2u_1(x,0)=\operatorname{diag}(x^2,1).
\]
Thus the positive principal direction at $q$ is the $x$-axis
for the first graph and the $y$-axis for the second.
Writing $K_i$ for the curvature of the graph of $u_i$, we get
\[
 K_i(x,0)=\frac{x^2}{(1+|Du_i(x,0)|^2)^2},\qquad
 \partial_{xx}K_i(0,0)=2 .
\]
Since $K_i$ is even in $x$, Taylor's formula in $x$ gives
\[
 K_i(x,y)=k(y_i^{-1}(y))+(1+o(1))x^2
 \qquad\text{as }(x,y)\to(0,0).
\]
Thus $K_i>0$ on a small punctured disc. Both graphs are convex,
since one eigenvalue of each Hessian stays positive near $q$.
As $k$ vanishes to infinite order and the graph and normal
coordinates agree to first order at $q$, both curvature Hessians
there equal $2\,\mathrm d\xi^2$.

\medskip
\noindent\emph{Step 3. Closing the graphs.}\par\nopagebreak

We next close both graphs using the same sphere. This should be well known to experts. We include a sketched proof for the convenience of readers. On the disc
$x^2+y^2<\rho^2$ its lower hemisphere is the graph of
\[
 v(x,y)=\rho/2-\sqrt{\rho^2-x^2-y^2}.
\]
For small $\rho$ we have $0\leq u_i\leq C\rho^2<\rho/4$.
Thus $v<u_i$ near the origin and $v>u_i$ near the boundary.
Replace each $u_i$ by the smooth maximum
\[
 \tfrac12\bigl(u_i+v+\chi(u_i-v)\bigr),
\]
where $\chi$ is the convolution of the absolute value with a
smooth even probability density supported in
$(-\epsilon,\epsilon)$. For small $\epsilon$ the new graph
agrees with $u_i$ near $q$ and with $v$ near the equator.
Where $|u_i-v|<\epsilon$, its height is at most
$C\rho^2+2\epsilon<\rho/2$ and its Hessian is
\[
 \frac{1+\chi'}2 D^2u_i+\frac{1-\chi'}2 D^2v
 +\frac{\chi''}2 D(u_i-v)\otimes D(u_i-v)>0,
\]
since $|\chi'|\leq1$ and $\chi''\geq0$.
Completing each graph with the upper hemisphere gives two smooth
convex spheres with induced metrics $g_0,g_1$. We identify them
by the graph coordinates on the lower caps and by the identity
on the common upper hemisphere.

\subsection{A one parameter family of metrics with a single curvature zero}\label{subsec:interpolate}
We will join $g_0$ to $g_1$ by a one parameter family, so that every metric on the path
satisfies the assumptions of Proposition~\ref{prop:nonflat}
at $q$. There are two natural interpolations. Interpolation of
the graph functions gives a metric on the whole sphere, whereas
interpolation of the Jacobi fields preserves the prescribed
curvature along the fixed geodesic. We use the second near $q$
and the first away from $q$.

\medskip
\noindent\emph{Step 1. The two interpolations.}\par\nopagebreak

Let $h_\lambda$ be the metric induced by interpolating the two
cap heights linearly, with weights $1-\lambda,\lambda$. This
joins $g_0$ to $g_1$ and preserves $\mathcal R_y$.
The interpolated height has positive definite Hessian off $q$
and the rest of the sphere is unchanged. At $q$, however,
\[
 D^2\bigl((1-\lambda)u_0+\lambda u_1\bigr)(0)
   =\operatorname{diag}(1-\lambda,\lambda),
 \qquad K_{h_\lambda}(q)=\lambda(1-\lambda).
\]
So $K_{h_\lambda}(q)>0$ when $0<\lambda<1$. Hence we need another interpolation between $g_0$ and $g_1$ in a small neighborhood of $q$.

To describe this new family of metrics, we work on geodesic polar coordinates. For $\lambda\in[0,1]$ let $E_\lambda=\exp_q^{h_\lambda}$ on
a common disc in $T_qS^2$, using the same orthonormal frame at
$q$. Put $(\xi,\eta)=(r\cos\vartheta,r\sin\vartheta)$ and write
\[
 E_\lambda^* h_\lambda=\dd r^2+J_\lambda^2\dd\vartheta^2,\qquad
 \mathcal K_\lambda=K_{h_\lambda}\circ E_\lambda .
\]
Reflection sends $\vartheta$ to $\pi-\vartheta$.
Geometrically, $J_\lambda$ measures the separation of neighboring
radial geodesics per unit angle. Since $K=-J_{rr}/J$, positive
curvature means that this separation is strictly concave in $r$. The idea is that we can use linear interpolation between $J_0$ and $J_1$ to retain the strict concavity and to get the same curvature on the given geodesics.
We take
\[
 \bar J_\lambda=(1-\lambda)J_0+\lambda J_1 .
\]
The the curvature of $\dd r^2+\bar J_\lambda^2\dd\vartheta^2$
at $r>0$ is
\begin{equation}\label{eq:avgK}
 -\frac{\partial_r^2\bar J_\lambda}{\bar J_\lambda}
 =\frac{(1-\lambda)J_0\mathcal K_0+\lambda J_1\mathcal K_1}
        {(1-\lambda)J_0+\lambda J_1}>0 .
\end{equation}
Note that the two curvatures on the right are evaluated at
$E_0(\xi,\eta)$ and $E_1(\xi,\eta)$, respectively. On the rays
$\vartheta=\pm\pi/2$ both are equal to $k(\pm r)$. Hence the
same is true of the new curvature.

\medskip
\noindent\emph{Step 2. Smoothness at the center.}\par\nopagebreak

Let $m_\lambda=\sqrt{\det(E_\lambda^*h_\lambda)}$, where
the determinant is taken in Cartesian coordinates $(\xi,\eta)$.
Then $J_\lambda/r=m_\lambda$. Integrating
$J_\lambda''=-\mathcal K_\lambda J_\lambda$ twice with
$J_\lambda(0)=0$, $J_\lambda'(0)=1$, we get
\[
 \frac{J_\lambda}{r}-1
 =-r^2\int_0^1(1-s)s\,
       (\mathcal K_\lambda m_\lambda)(s\xi,s\eta)\dd s .
\]
Thus $(J_\lambda/r-1)/r^2$ is smooth in $(\xi,\eta,\lambda)$.
The same holds with $J_\lambda$ replaced by $\bar J_\lambda$.
Consequently the metric
\[
 \mathrm d\xi^2+\mathrm d\eta^2+
 \frac{(\bar J_\lambda/r)^2-1}{r^2}
       (\xi\,\mathrm d\eta-\eta\,\mathrm d\xi)^2
\]
extends smoothly across $q$. Both $\mathcal K_i$ have the expansion
$\xi^2+O(r^3)$ in their respective normal coordinates. The
weighted average has the same expansion, so its Hessian at $q$
is $2\,\mathrm d\xi^2$.

\medskip
\noindent\emph{Step 3. Joining the two metrics.}\par\nopagebreak

It remains to replace $\bar J_\lambda$ by $J_\lambda$ away
from zero while keeping the radial second derivative negative.
A cutoff applied directly to the difference gives terms of the
same order as the second derivative of that difference. We will
instead subtract a convex function from $\bar J_\lambda$.

The integral formula in Step 2 gives
\[
 J_\lambda=r-\tfrac16\lambda(1-\lambda)r^3+O(r^4),\qquad
 \bar J_\lambda=r+O(r^4).
\]
Since $\bar J_\lambda-J_\lambda$ vanishes identically for
$\lambda=0,1$, we have, more precisely,
\[
 \bar J_\lambda-J_\lambda
 =\lambda(1-\lambda)r^3\big(\tfrac16+rE(r,\vartheta,\lambda)\big)
\]
with $E$ smooth. Indeed, one can subtract the cubic term from the difference
and divide by $r^4$ using Taylor's formula. The quotient still
vanishes at both endpoints, so we may divide by $\lambda$ and
$1-\lambda$ successively.

For fixed $\lambda,\vartheta$ put
\[
 D(r)=\frac{\bar J_\lambda-J_\lambda}{r^2}
 =\lambda(1-\lambda)\bigl(r/6+O(r^2)\bigr).
\]
It follows that on a sufficiently small interval $0<r\leq a$,
uniformly in $\lambda,\vartheta$,
\[
 D\geq0,\qquad 2D'\geq r|D''|.
\]
We keep the factor $D$ and replace $r^2$ by a smooth convex
function $b$ satisfying
\[
 0\leq b(r)\leq r^2,\qquad b=0\ \text{near }0,\qquad
 b(r)=r^2\ \text{for }r\geq a .
\]

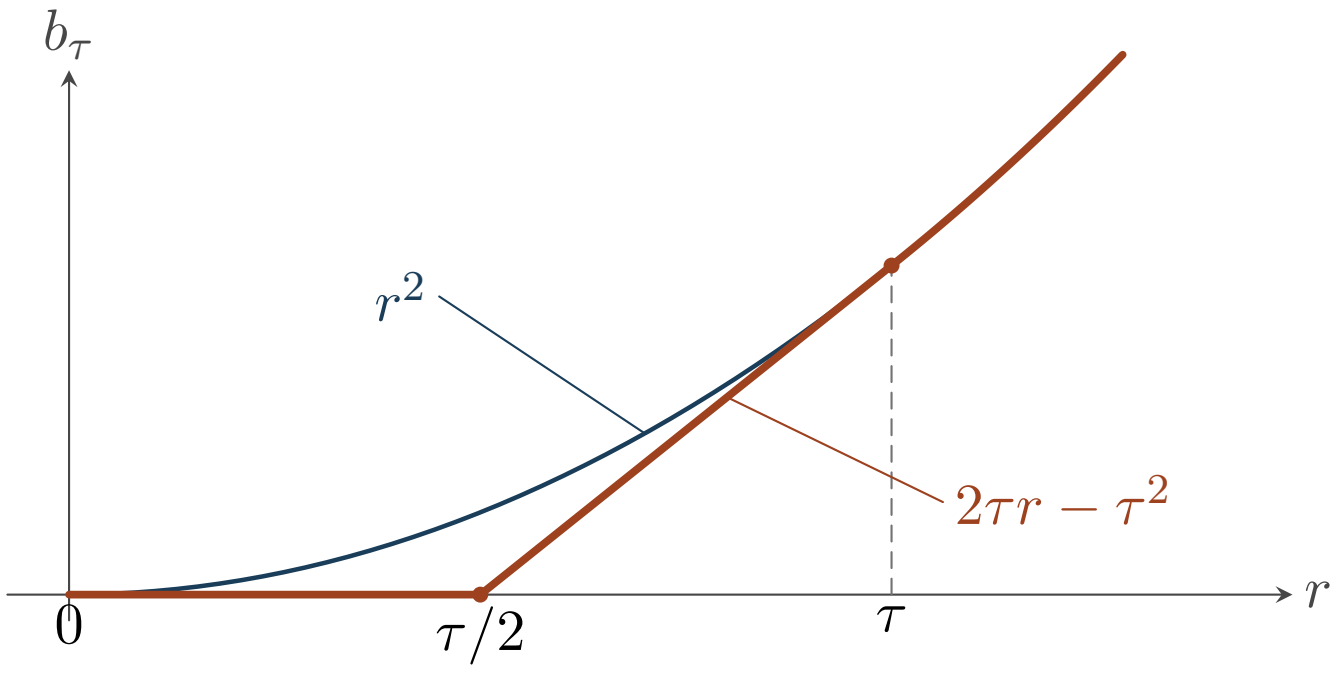
\begin{figure}[htbp]
\centering
\begin{tikzpicture}[sketch,x=6.8cm,y=3.4cm]
 \draw[axisline] (-.06,0)--(1.19,0) node[right] {$r$};
 \draw[axisline] (0,-.05)--(0,1.02) node[above] {$b_\tau$};
 \draw[outline,domain=0:1.025,samples=50] plot(\x,{\x*\x});
 \draw[guide] (.8,0)--(.8,.64);
 \draw[accent,line width=1.45pt] (0,0)--(.4,0)--(.8,.64);
 \draw[markink,line width=1.45pt,domain=.8:1.025,samples=30] plot(\x,{\x*\x});
 \draw[markink,thin] (.64,.384)--(.85,.18) node[right] {$2\tau r-\tau^2$};
 \draw[curveink,thin] (.56,.3136)--(.36,.58) node[left] {$r^2$};
 \fill[markink] (.4,0) circle (1.5pt) (.8,.64) circle (1.5pt);
 \node[below] at (0,0) {$0$};
 \node[below] at (.4,0) {$\tau/2$};
 \node[below] at (.8,0) {$\tau$};
\end{tikzpicture}
\caption{The convex function $b_\tau$ follows the tangent line
from its zero at $\tau/2$ to its point of contact at $\tau$.
Averaging in $\tau$ preserves both the flat part near $0$
and the parabola for $r\geq a$.}
\label{fig:join}
\end{figure}

To construct $b$, take the tangent to the parabola at
$\tau\in(a/2,a)$ and set
\[
 b_\tau(r)=
 \begin{cases}
  0,&0\leq r\leq\tau/2,\\
  2\tau r-\tau^2,&\tau/2\leq r\leq\tau,\\
  r^2,&r\geq\tau .
 \end{cases}
\]
Each $b_\tau$ is convex and lies below $r^2$; see Figure~\ref{fig:join}.
Let $\zeta$ be a smooth nonnegative function supported in
$(a/2,a)$ with integral one. Averaging gives
\[
 b(r)=\int b_\tau(r)\zeta(\tau)\dd\tau
 =r^2\int_0^r\zeta(\tau)\dd\tau
   +\int_r^{2r}(2\tau r-\tau^2)\zeta(\tau)\dd\tau .
\]
The first expression shows convexity; the second shows smoothness.
In particular, $b=0$ for $r\leq a/4$ and $b=r^2$ for $r\geq a$.

Define in the polar disc
\begin{equation}\label{eq:path}
 E_\lambda^*g_\lambda=\mathrm dr^2+
 \bigl(\bar J_\lambda-b(r)D(r)\bigr)^2\,\mathrm d\vartheta^2 .
\end{equation}
The function $\bar J_\lambda-bD$ lies between
$J_\lambda$ and $\bar J_\lambda$, so it is positive for
$r>0$. Since $b$ is convex and $b(0)=0$, we have
$0\leq b\leq rb'$. Thus on $0<r\leq a$,
\[
 (bD)''=b''D+2b'D'+bD''
 \geq b'(2D'-r|D''|)\geq0 .
\]
It follows that $(\bar J_\lambda-bD)''<0$, as required.
For $r\geq a$ the metric is $h_\lambda$, so we extend it by
$h_\lambda$ to the rest of the sphere. The path is smooth,
preserves $\mathcal R_y$, and has the prescribed end metrics
since $D$ vanishes identically at $\lambda=0,1$.

Near $q$ the metric is given by $\bar J_\lambda$. The radial
curves are still unit speed geodesics, so $(\xi,\eta)$ are also
normal coordinates for $g_\lambda$ there. In particular,
\eqref{eq:avgK} gives both the prescribed curvature as a function
of signed arclength and $\nabla^2_{g_\lambda}K_{g_\lambda}(q)
=2\,\mathrm d\xi^2$.

\subsection{Compactness of the embeddings}

Let $X_\lambda$ be the convex $C^{1,1}$ isometric embedding
of $g_\lambda$ given by Guan and Li \cite{GL} and Hong-Zuily \cite{HZ}. All the metrics
agree at $q$. We take $X_\lambda(q)=0$ and send the ordered
unit vectors along the two axes at $q$, followed by the inward
normal, to the standard frame of $\R^3$. By rigidity this
determines $X_\lambda$ uniquely. We claim that
\begin{equation}\label{eq:compact}
 \sup_\lambda\|X_\lambda\|_{C^{1,1}}<\infty,\qquad
 X_{\lambda_j}\longrightarrow X_\lambda\quad\text{in }C^1(S^2)
 \quad\text{if }\lambda_j\to\lambda ,
\end{equation}
with smooth convergence on compact sets away from $q$.

For the estimate we may first approximate the metrics by metrics
of positive curvature. In a fixed coordinate disc centered at
$q$, take a smooth function $\phi$ supported in the disc and
equal to $-|z|^2$ near zero. Then $-\Delta_{g_\lambda}\phi\geq c>0$
on a smaller disc, uniformly in $\lambda$. On its complement
$K_{g_\lambda}$ has a uniform positive lower bound. Hence for
all sufficiently small $\tau>0$ the metrics $e^{2\tau\phi}g_\lambda$
have curvature
\[
 e^{-2\tau\phi}(K_{g_\lambda}-\tau\Delta_{g_\lambda}\phi)>0 .
\]
Their normalized embeddings are smooth by Nirenberg \cite{Nir}.

The curvatures, their intrinsic Laplacians and the diameters
are uniformly bounded. Since the intrinsic diameters also bound
the radii of the enclosing balls centered at the origin, the
mean curvature estimate of Guan and Li \cite[Proposition]{GL}
and convexity bound both principal curvatures. The Gauss formula
then gives uniform $C^{1,1}$ bounds in fixed intrinsic charts.

Let $\tau\to0$ with $\lambda$ fixed. Any $C^1$ subsequential
limit is an isometric immersion whose tangent planes support
the image. Thus the image lies on the boundary of its convex
hull. The hull has interior, since a compact surface cannot
immerse in a plane. Its boundary is a topological sphere.
By invariance of domain the immersion is a local homeomorphism
into this sphere, hence a covering by compactness. It is therefore
one-to-one. By rigidity the limit is $X_\lambda$, which inherits
the same uniform bound. Applying this compactness argument to
$X_{\lambda_j}$ proves \eqref{eq:compact}. The interior estimates
in Section~\ref{subsec:leg}, first for the approximations and
then for $X_{\lambda_j}$, give smoothness and smooth convergence
away from $q$.

In particular we can take the tangent graphs $u_\lambda$ on a
common disc. Indeed, the tangent projections have derivative $I$
at $q$ in the fixed cap coordinates and uniform $C^{1,1}$ bounds.
Their local inverses therefore have uniform $C^{1,1}$ bounds on
a smaller disc and converge in $C^1$ as $\lambda_j\to\lambda$.
Composing with the heights and with the normal coordinate maps
gives the same assertions for $u_\lambda$ and $\Psi_\lambda$.
The convergence is smooth off zero.

\subsection{The positive principal direction}

\begin{proof}[Proof of Theorem~\ref{thm:main}]
Suppose every metric $g_\lambda$ admits a $C^2$ isometric
embedding. By convexity and rigidity each $X_\lambda$ is then
$C^2$. Reflection makes $D^2u_\lambda(0)$ diagonal, and
Proposition~\ref{prop:nonflat} gives rank one. Thus
\[
 E_x=\{\lambda:u_{\lambda,xx}(0)>0\},\qquad
 E_y=\{\lambda:u_{\lambda,yy}(0)>0\}
\]
partition $[0,1]$, with $0\in E_x$ and $1\in E_y$.
We show that both sets are relatively open.

\medskip
\noindent\emph{Step 1. Openness of $E_y$.}\par\nopagebreak

Fix $\lambda_*\in E_y$. On the fixed geodesic the tangent
graph of $X_{\lambda_*}$ separates quadratically from the
tangent plane. Thus $Y_h\leq C\sqrt h$ for this graph, while
$X_h\leq Ch^{1/4}$ by Lemma~\ref{lem:geometry}. Choose a fixed
$0<\kappa\leq\kappa_0$ as in that lemma. The threshold there
is uniform along the path by \eqref{eq:compact} and the smooth
dependence of the metrics. For one height $h_0$ below this
threshold, sufficiently small, the square
$[-h_0^\kappa,h_0^\kappa]^2$ lies in the common disc and
\[
 u_{\lambda_*}>h_0\quad\text{on its boundary}.
\]
The strict inequality persists for nearby parameters. By
convexity their sections at height $h_0$ lie inside the same
square. Lemma~\ref{lem:geometry} now gives $u_{\lambda,yy}(0)>0$.

\medskip
\noindent\emph{Step 2. Openness of $E_x$.}\par\nopagebreak

At a parameter in $E_x$ fix $c>0$ such that the reference graph
satisfies $u_{xx}>4c$ near the origin. For a nearby graph write
\[
 f=\det D^2u=\tilde K(1+|Du|^2)^2,\qquad \tilde K=K\circ\Psi .
\]
Here $K$ is written in normal coordinates. Since $\tilde K$ is even in
$x$ and uniformly $C^{1,1}$, $|\tilde K_x|\leq Cx$ for $x\geq0$.
On $[0,r]\times[-r,r]$ compare $u_x$ with
\[
 F=cx(1+Ay^2),\qquad A\gg1,\quad Ar^2\leq 1/6.
\]
For fixed $A,r$, $u_x\geq F$ on the boundary for all nearby
parameters. At $x=0$ both vanish. At $x=r$ use $C^1$ convergence,
and on $y=\pm r$ integrate $u_{xx}\geq 2c$ from $x=0$, using
$C^2$ convergence away from the origin.

At a negative interior minimum of $u_x-F$ the graph is smooth,
$0\leq u_x<F$, $u_{xx}=c(1+Ay^2)$ and $u_{xy}=2Acxy$. Differentiating
the determinant and using $D^2 u_x\geq D^2F$ gives
\[
 \begin{aligned}
 f_x&=tr\Big(\cof(D^2u)^t D^2 u_x\Big)\geq tr\Big(\cof(D^2u)^t D^2F\Big)\\
    &=2Acx\,u_{xx}-4Acy\,u_{xy}=2Ac^2x(1-3Ay^2)\geq Ac^2x.
 \end{aligned}
\]
On the other hand $|u_y|\leq Cr$ and
\[
 |u_x u_{xx}+u_y u_{xy}|\leq Cx(1+Ar^2)\leq C'x .
\]
It follows from
\[
 f_x=\tilde K_x(1+|Du|^2)^2+4\tilde K(1+|Du|^2)(u_x u_{xx}+u_y u_{xy})
\]
that $|f_x|\leq C''x$ at the minimum, independently of $A$. Choose $A$ large, then $r$
small, and finally the parameter close to the reference one.
This contradiction gives $u_x\geq F$. Dividing by $x$ at $y=0$
and letting $x\downarrow0$ gives $u_{xx}(0)\geq c$.

Thus $E_x$ and $E_y$ are disjoint nonempty open sets covering
$[0,1]$, contrary to connectedness. Consequently
some $g_\lambda$, $0<\lambda<1$, admits no $C^2$ isometric
embedding. Its convex $C^{1,1}$ embedding is smooth off $q$,
as proved above.
\end{proof}

\end{document}